\documentclass[11pt]{amsart}
\usepackage[margin=1.15in]{geometry}
\usepackage{amsmath,amssymb,amsthm,mathtools,booktabs,enumitem, xcolor}
\usepackage[colorlinks=true,linkcolor=blue!55!black,citecolor=green!40!black,urlcolor=blue!55!black]{hyperref}

\newtheorem*{theorem*}{Theorem}
\theoremstyle{plain}
\newtheorem{theorem}{Theorem}[section]
\newtheorem{proposition}[theorem]{Proposition}
\newtheorem{lemma}[theorem]{Lemma}
\newtheorem{corollary}[theorem]{Corollary}

\theoremstyle{definition}
\newtheorem{definition}[theorem]{Definition}
\newtheorem{example}[theorem]{Example}

\theoremstyle{remark}
\newtheorem{remark}[theorem]{Remark}
\numberwithin{equation}{section}

\newcommand{\LO}{\operatorname{LO}}
\newcommand{\BO}{\operatorname{BO}}
\newcommand{\Aut}{\operatorname{Aut}}
\newcommand{\Ann}{\operatorname{Ann}}
\newcommand{\Fix}{\operatorname{Fix}}
\newcommand{\Z}{\mathbb{Z}}
\newcommand{\Q}{\mathbb{Q}}
\newcommand{\R}{\mathbb{R}}
\newcommand{\N}{\mathbb{N}}
\newcommand{\inv}[1]{\overline{#1}}
\newcommand{\sg}{\operatorname{sg}}

\makeatletter
\@namedef{subjclassname@2020}{\textup{2020} Mathematics Subject Classification}
\makeatother

\title{Orderability of skew braces}

\author{Valeriy G. Bardakov} 
\address{Sobolev Institute of Mathematics, Acad. Koptyug ave. 4, 630090 Novosibirsk, Russia.}
\address{Novosibirsk State Agrarian University, Dobrolyubova str., 160, 630039 Novosibirsk, Russia.}
\address{Regional Scientific and Educational Mathematical Center of Tomsk State University, Lenin ave. 36, 634009 Tomsk, Russia.}
\email{bardakov@math.nsc.ru}

\author{Mahender Singh}
\address{Department of Mathematical Sciences, Indian Institute of Science Education and Research (IISER) Mohali, Sector 81,  S. A. S. Nagar, P. O. Manauli, Punjab 140306, India.}
\email{mahender@iisermohali.ac.in}


\begin{document}

\begin{abstract}
A skew brace is left-orderable if it admits a total order invariant under left multiplication in both group operations. We show that such orders are exactly the $\lambda$-invariant positive cones of the additive group, and develop analogues of three cornerstones of the theory of orderable groups. We prove a Burns--Hale theorem with left ideals in place of subgroups. For countable left nilpotent skew braces with torsion-free nilpotent additive group, the space of left-orderings is either finite, of cardinality $2^n$ exactly when the isolated left ideals form a chain of length $n$, or a Cantor set, which recovers Navas's theorem. For left-orderable braces with torsion-free abelian additive group of finite rank, we count left-orderings via composition series of the associated rational module. We also construct a brace, with additive group of infinite rank, that has exactly countably infinitely many left-orderings, showing that the analogue of Linnell's theorem fails for braces. Finally, we give a sufficient condition for bi-orderability via the annihilator and show that positive cones of braces yield non-degenerate sub-solutions of the Yang--Baxter equation.
\end{abstract}

\maketitle

\section{Introduction}\label{section intro}

A set-theoretic solution to the Yang--Baxter equation is a pair $(X,r)$, where $X$ is a set and $r:X\times X\to X\times X$ is a map satisfying $$(r\times\mathrm{id})(\mathrm{id}\times r)(r\times\mathrm{id})=(\mathrm{id}\times r)(r\times\mathrm{id})(\mathrm{id}\times r).$$  The study of such solutions was proposed by Drinfel'd \cite{MR1183474}. Skew left braces, introduced by Guarnieri and Vendramin \cite{MR3647970} as a non-commutative generalisation of Rump's braces \cite{MR2278047}, give bijective non-degenerate set-theoretic solutions and are central to their classification. We refer the reader to the recent monographs \cite{BardakovElhamdadiSingh, MR5049661} for an introduction to the subject.
\par

A skew brace $(H,\cdot,\circ)$ carries two group structures on a set, and orderability of each of the two groups has already played a role in the theory. Most notably, a finite involutive non-degenerate solution is a multipermutation solution if and only if its structure group is left-orderable. One implication is due to Jespers and Okni\'nski \cite{MR2189580} and Chouraqui \cite{MR3572046}, and the other to Bachiller, Ced\'o, and Vendramin \cite{MR3815290}. See also Lebed and Vendramin \cite{MR3974961}. On the other hand, the theory of orderable groups is rich with numerous foundational results, such as the Burns--Hale theorem \cite{MR0310046}, Linnell's theorem \cite{MR2765563} and Navas's theorem \cite{MR2766228} on the topology of the space of left-orderings. The purpose of this paper is to develop the corresponding theory for skew braces.

\begin{definition}\label{definition  orderable}
A skew brace $(H,\cdot,\circ)$ is \emph{left-orderable} if there is a total order $<$ on $H$ such that $x<y$ implies $z\cdot x<z\cdot y$ and $z\circ x<z\circ y$ for all $x,y,z\in H$. It is \emph{bi-orderable} if there is a total order on $H$ invariant under left and right multiplication in both group operations.
\end{definition}

This should be compared with the weaker conditions that only $(H,\cdot)$, or only $(H,\circ)$, be left-orderable. Our first observation (Proposition~\ref{proposition cone}) is that left-orderings of $(H, \cdot, \circ)$ correspond bijectively to positive cones $P$ of $(H,\cdot)$ with $\lambda_a(P)=P$ for all $a\in H$, where $\lambda$ is the associated action of the multiplicative group on the additive group of the skew brace. Thus, the set $\LO(H, \cdot, \circ)$ of left-orderings of $(H, \cdot, \circ)$ is the fixed-point set of the group $\Lambda_H=\lambda(H)$ acting on the space of left-orderings of the additive group $(H, \cdot)$. If $(H,\cdot,\circ)$ is left-orderable, then $\Lambda_H$ is itself left-orderable (Proposition~\ref{proposition necessary}), and we show in Section~\ref{section basic} that a skew brace with $\cdot\neq\circ$ whose $\lambda$-image is finite, or whose additive or multiplicative group is infinite cyclic, is never left-orderable. In particular, the skew brace of the structure group of a finite non-degenerate involutive solution is left-orderable only when the solution is the flip (Proposition~\ref{proposition structure-group}).
\par

We are not aware of any earlier treatment of orderings compatible with both operations of a skew brace. Orderability has, however, been studied for quandles, which also give set-theoretic solutions to the Yang--Baxter equation. A quandle $(X,*)$, with right distributive operation $*$, gives the solution $r(x,y)=(y,\,x*y)$. Left-, right- and bi-orderability of quandles, in particular of fundamental quandles of links in the 3-sphere, were investigated in \cite{MR4330281}, where it was shown, for instance, that the fundamental quandles of many fibered prime knots are right-orderable, whereas those of most non-trivial torus links are not. The present paper may be viewed as a counterpart of \cite{MR4330281} for the solutions arising from skew braces. Moreover, the notion has counterparts in the literature on ordered groups, which we shall use. By Proposition~\ref{proposition relative}, left-orderings of $(H, \cdot, \circ)$ are exactly the relative orders, in the sense of \cite{MR3889098,MR4243072}, of the group $\Omega(H)=(H,\cdot)\rtimes \Lambda_H$ with respect to $\Lambda_H$. Orders invariant under a single automorphism of a torsion-free abelian group of finite rank were characterised by Linnell, Rhemtulla, and Rolfsen \cite{MR2423810}. Bi-orderings of a group $G$ are the left-orderings of the almost trivial skew brace of $G$, so results on bi-orderings of groups, such as those of Buttsworth \cite{MR0279013}, Kazmi \cite{MR4926931}, Kopytov \cite{Kopytov} and Medvedev \cite{Medvedev}, are special cases of the present setting.
\par

We now state our main results. The well-known Burns--Hale theorem asserts that a group is left-orderable if and only if each of its non-trivial finitely generated subgroups admits a non-trivial homomorphism into a left-orderable group. The literal analogue for skew braces is false (Example~\ref{example naive-BH}). The correct statement replaces non-triviality of the homomorphism by non-triviality on left ideals.

\begin{theorem*}[see Theorem~\ref{theorem  burns-hale}]
For a skew brace $(H, \cdot, \circ)$, the following statements are equivalent:
\begin{enumerate}[label=\textup{(\arabic*)}]
\item $(H, \cdot, \circ)$ is left-orderable.
\item Every finitely generated sub-brace of $(H, \cdot, \circ)$ is left-orderable.
\item For every finitely generated sub-brace $K$ of $(H, \cdot, \circ)$ and every non-trivial finitely generated left ideal $M$ of $K$, there is a homomorphism of skew braces $\varphi:K\to L$ with $L$ left-orderable and $\varphi(M)\neq 1$.
\item For every such $K$ and $M$, there are a left-ordered group $L$ on which $(K,\circ)$ acts by order-preserving automorphisms and a non-trivial $K$-equivariant homomorphism $(M,\cdot)\to L$.
\end{enumerate}
\end{theorem*}

Navas \cite{MR2766228} proved that the space of left-orderings of a non-trivial countable torsion-free nilpotent group that is not rank-one abelian is homeomorphic to the Cantor set. This, too, has no literal analogue for skew braces. In fact, the brace on $\Z \times \Z$ with $(a,b)\circ(c,d)=(a+c,b+d+ac)$ has both groups isomorphic to $\Z \times \Z$, but has exactly four left-orderings. The following dichotomy shows that finiteness occurs exactly when the isolated left ideals form a finite chain, and it recovers Navas's theorem for trivial skew braces (Corollary~\ref{corollary navas}).
\par

\begin{theorem*}[see Theorem~\ref{theorem  cantor}]
Let $(H, \cdot, \circ)$ be a countable left nilpotent skew brace such that $(H,\cdot)$ is torsion-free nilpotent. Then $\LO(H, \cdot, \circ)\neq\emptyset$, and exactly one of the following statements holds:
\begin{enumerate}[label=\textup{(\arabic*)}]
\item The isolated left ideals of $(H, \cdot, \circ)$ form a finite chain, and $|\LO(H, \cdot, \circ)|=2^n$, where $n$ is the number of strict inclusions in the chain.
\item $\LO(H, \cdot, \circ)$ is homeomorphic to the Cantor set.
\end{enumerate}
\end{theorem*}

For braces whose additive group is torsion-free abelian of finite rank, we obtain a complete count in terms of module theory.

\begin{theorem*}[see Theorem~\ref{theorem  finite-rank}]
Let $(H, \cdot, \circ)$ be a left-orderable brace such that $(H,\cdot)$ is torsion-free abelian of finite rank, and set $V=(H,\cdot)\otimes_\Z\Q$. If some section of the $\Lambda_H$-module $V$ is isomorphic to $X\oplus X$ with $X$ simple, then $|\LO(H, \cdot, \circ)|=2^{\aleph_0}$. Otherwise,
$$
|\LO(H, \cdot, \circ)|=c(V)\prod_{i=1}^{\ell}2\,|\Sigma(X_i)|,
$$
where $c(V)$ is the number of composition series of $V$ as a $\Q[\Lambda_H]$-module, $X_1,\dots,X_\ell$ are its composition factors, counted with multiplicity, and $\Sigma(X_i)$ is the set of embeddings of the field generated by the action of $\Lambda_H$ on $X_i$ into $\R$ that are positive on $\Lambda_H$.
\end{theorem*}

Linnell \cite{MR2765563} proved that a group has either finitely many or uncountably many left-orderings. For almost trivial skew braces, the analogous statement fails, since Buttsworth \cite[Theorem 3.1]{MR0279013} constructed groups with exactly countably infinitely many bi-orderings (see Section~\ref{section linnell}). We show that it fails even for braces, by carrying out the mechanism of Buttsworth's examples in that setting.

\begin{theorem*}[see Theorem~\ref{theorem  linnell}]
The following statements hold:
\begin{enumerate}[label=\textup{(\arabic*)}]
\item There exists a brace with exactly countably infinitely many left-orderings.
\item If some left-ordering of a skew brace $(H, \cdot, \circ)$ has infinitely many $\lambda$-invariant convex subgroups, then $\LO(H, \cdot, \circ)$ contains a Cantor set. Hence, if $\LO(H, \cdot, \circ)$ is countable, then every left-ordering of $(H, \cdot, \circ)$ has only finitely many $\lambda$-invariant convex subgroups.
\item The dichotomy ``finite or uncountable'' holds for skew braces with torsion-free abelian additive group of finite rank, and for left nilpotent skew braces with torsion-free nilpotent additive group.
\end{enumerate}
\end{theorem*}

Bi-orderability of skew braces is discussed in Section~\ref{section bi}, where the main result (Theorem~\ref{theorem  central-filtration}) is an analogue of the bi-orderability of residually torsion-free nilpotent groups, formulated in terms of the annihilator of the skew brace. Finally, in Section~\ref{section ybe}, we show that the positive cone of a left-ordering that is bi-invariant for the additive group is a non-degenerate sub-solution of the original solution associated with the skew brace (Theorem~\ref{theorem  subsolution}).
\medskip

\section{Preliminaries}\label{section prelim}

\subsection{Skew braces}
A \emph{skew left brace} is a triple $(H,\cdot,\circ)$, where $(H,\cdot)$ and $(H,\circ)$ are groups and
$$
a\circ(b\cdot c)=(a\circ b)\cdot a^{-1}\cdot(a\circ c)
$$
for all $a,b,c\in H$. The two groups have the same identity $1$. We write $a^{-1}$ for the inverse of $a$ in $(H,\cdot)$ and $\inv{a}$ for its inverse in $(H,\circ)$. We call $(H,\cdot)$ the \emph{additive group} and $(H,\circ)$ the \emph{multiplicative group}, even if $(H,\cdot)$ is not abelian. For simplicity, throughout this paper, we use the term skew brace to mean skew left brace. If $(H,\cdot)$ is abelian, then $H$ is called a \emph{brace}. 
\par

The map
$$
\lambda:(H,\circ)\to\Aut(H,\cdot) \quad \textrm{given by} \quad \lambda_a(b)=a^{-1}\cdot(a\circ b)
$$
for all $a, b \in H$, is a group homomorphism, and we denote the image of $\lambda$ by $\Lambda_H$. We shall use repeatedly that
\begin{equation}\label{eq:lambda-basic}
a\circ b=a\cdot\lambda_a(b),\qquad \lambda_a(\inv{a})=a^{-1} \quad \textrm{and} \quad \inv{a}\circ b=\lambda_{\inv{a}}(a^{-1}\cdot b),
\end{equation}
where the last identity holds since $\inv{a}\circ b=\inv{a}\cdot\lambda_{\inv a}(b)=\lambda_{\inv a}(a^{-1})\cdot\lambda_{\inv a}(b)$. A subset $X$ of $H$ is called \emph{$\lambda$-invariant} if $\lambda_a(X)=X$ for all $a\in H$, that is, if it is $\Lambda_H$-invariant.
\par

A \emph{sub-brace} is a subset which is a subgroup for both operations. A \emph{left ideal} of $H$ is a subgroup of $(H,\cdot)$ invariant under $\Lambda_H$. By \eqref{eq:lambda-basic}, a left ideal is a subgroup of $(H,\circ)$, and hence a sub-brace. If $K$ is a sub-brace and $X\subseteq K$, then the left ideal of $K$ generated by $X$ is the subgroup of $(K,\cdot)$ generated by $\{\lambda_k(x)\mid k\in K,\,x\in X\}$. An \emph{ideal} is a left ideal that is normal in both $(H,\cdot)$ and $(H,\circ)$, and quotients by ideals are again skew braces. A \emph{homomorphism of skew braces} is a map that is a homomorphism for both operations. Such a map $\varphi:K\to L$ satisfies $\varphi(\lambda_k(x))=\lambda_{\varphi(k)}(\varphi(x))$ for all $k,x\in K$.

\par

If $(H,\cdot)$ is a group, then $(H,\cdot,\cdot)$ is the \emph{trivial} skew brace, that is, we have $\cdot=\circ$, and $(H,\cdot,\cdot^{\mathrm{op}})$, with $a\circ b=b\cdot a$, is the \emph{almost trivial} skew brace. In the latter case, $\lambda_a(b)=a^{-1}ba$.
\par

Given a skew brace $(H,\cdot,\circ)$, we set $a*b=\lambda_a(b)\cdot b^{-1}$ for $a, b \in H$. Let $H^1=H$ and let $H^{n+1}$ be the subgroup of $(H,\cdot)$ generated by the set $\{a*b \mid a\in H, \, b\in H^n\}$. We say that $(H,\cdot,\circ)$ is \emph{left nilpotent} if $H^{m+1}=1$ for some $m$ \cite[Definition 2.22]{MR3957824}.
\par

The \emph{annihilator} of a skew brace $(H,\cdot,\circ)$ is defined to be $$\Ann(H)=\ker(\lambda)\cap Z(H,\cdot)\cap\Fix(\lambda),$$ where $\Fix(\lambda)=\{x\in H\mid\lambda_a(x)=x\text{ for all }a\in H\}$.
\par

The following elementary construction, which is a special case of the $\lambda$-cyclic skew braces of \cite[Definition 3.1]{MR4346001}, will supply many examples.

\begin{lemma}\label{lemma construction}
Let $(H, \cdot)$ be a group, $\phi\in\Aut(H, \cdot)$ and $\beta:(H, \cdot)\to(\Z, +)$ a homomorphism with $\beta\,\phi=\beta$. Then setting $a\circ b=a\cdot\phi^{\beta(a)}(b)$ for all $a, b \in H$ defines a skew brace $(H,\cdot,\circ)$ with $\lambda_a=\phi^{\beta(a)}$ for all $a\in H$.
\end{lemma}

\begin{proof}
We have $\beta(a\circ b)=\beta(a)+\beta(b)$, which gives $(a\circ b)\circ c=a\cdot\phi^{\beta(a)}(b)\cdot\phi^{\beta(a)+\beta(b)}(c)=a\circ(b\circ c)$. The identity is $1$, and $\inv{a}=\phi^{-\beta(a)}(a^{-1})$. Further, $a\circ(b \cdot c)=a \cdot \phi^{\beta(a)}(b) \cdot \phi^{\beta(a)}(c)=(a\circ b) \cdot a^{-1}  \cdot (a\circ c)$.
\end{proof}
\medskip

\subsection{Left-orderable groups}
A \emph{positive cone} of a group $G$ is a subset $P$ with $P\cdot P\subseteq P$ and $G=P\sqcup P^{-1}\sqcup\{1\}$. Left-orderings of $G$ correspond to positive cones via $x<y\iff x^{-1}y\in P$. Throughout, for a subgroup $\Lambda\leq\Aut(G)$, we let $\LO_\Lambda(G)$ denote the set of positive cones $P$ of $G$ with $\phi(P)=P$ for all $\phi\in\Lambda$. It turns out that $\LO_\Lambda(G)$ is a closed subset of the power set of $G$ equipped with the product topology, and is thus compact, Hausdorff and totally disconnected.  A positive cone $P\in\LO_\Lambda(G)$ is \emph{isolated} if there is a finite subset $F\subseteq G$ such that no other element of $\LO_\Lambda(G)$ has the same intersection with $F$. If $G$ is countable, then $\LO_\Lambda(G)$ is metrisable. Hence, if it is non-empty and has no isolated points, then it is homeomorphic to the Cantor set by Brouwer's characterisation \cite[Theorem 3]{Brouwer}. See \cite{MR2069015} for this topology in the group case.
\par

A subgroup $N$ of a group $G$ is called \emph{isolated} if $x^k\in N$ for some $k\geq1$ implies that $x\in N$. In other words, $N$ is closed under taking roots. A subgroup $C$ of a left-ordered group $G$ is \emph{convex} if $c_1<g<c_2$ with $c_1,c_2\in C$ implies that $g\in C$. The following facts are well-known; see, for instance, \cite{MR3560661, MR1393199}.

\begin{lemma}\label{lem:order-facts}
The following assertions hold: 
\begin{enumerate}
\item The convex subgroups of a left-ordered group $G$ form a chain under inclusion. 
\item The union and the intersection of any non-empty family of convex subgroups are convex subgroups.
\item A convex subgroup is isolated.  
\end{enumerate}
\end{lemma}

The \emph{length} of a finite chain is its number of strict inclusions.

\begin{lemma} \label{lemma roots isolated subgroup}
The following assertions hold for a torsion-free nilpotent group $G$:
\begin{enumerate}
\item Roots are unique, that is, $x^k=y^k$ with $k\geq 1$ implies that $x=y$ \cite[Theorem 2.7]{MR3729243}.
\item If $x^k$ and $y^l$ commute with $k,l\geq 1$, then $x$ and $y$ commute \cite[Section 5.2]{MR3729243}. Indeed, $(y^{-l}xy^{l})^k=y^{-l}x^ky^{l}=x^k$, and hence $y^{-l}xy^{l}=x$ by assertion (1). Then $(x^{-1}yx)^l=x^{-1}y^lx=y^l$, and hence $x^{-1}yx=y$ by assertion (1) again.
\item The quotients of the upper central series are torsion-free, and the quotient of $G$ by an isolated normal subgroup is torsion-free nilpotent \cite[Corollary 2.20]{MR3729243}.
\end{enumerate}
\end{lemma}

A pair $C\subsetneq D$ of consecutive convex subgroups of a left-ordered group $G$ is called a \emph{jump}. Furthermore, a left-ordering on $G$ is called \emph{Conradian} if for each jump $(C,D)$, the subgroup $C$ is normal in $D$ and $D/C$ embeds in $(\R,+)$ by an order-preserving homomorphism \cite{MR0106954}. It is known that each left-ordering of a nilpotent group is Conradian \cite{MR0294201, MR0311538}; see also \cite[Theorem~2.4.2]{MR1393199}.
\par

A left-ordering of a group $G$ is called \emph{Archimedean} if for all $x,y\in G$ with $1<x$, there exists $n\geq1$ such that $y<x^n$. By H\"older's theorem \cite{Holder}, an Archimedean left-ordered group is abelian and embeds in $(\R,+)$ by an order-preserving homomorphism, which is unique up to a positive scalar. In particular, each order-preserving automorphism of a non-trivial subgroup of $(\R,+)$ is multiplication by a positive real number.
\medskip

\section{Left-orderable skew braces}\label{section basic}
In this section, we develop the idea of left-orderability of skew braces.

\begin{proposition}\label{proposition cone}
Let $(H, \cdot, \circ)$ be a skew brace. The map sending a total order $<$ to $P=\{x\in H\mid 1< x\}$ is a bijection from the set of left-orderings of $(H, \cdot, \circ)$ to the set $\LO_{\Lambda_H}(H,\cdot)$. Moreover, for such a $P$, we have $P\circ P\subseteq P$ and $\inv{P}=P^{-1}$, so that $P$ is a positive cone of $(H,\circ)$ inducing the same order.
\end{proposition}

\begin{proof}
Let $<$ be a total order on $H$ that is left-invariant for $(H,\cdot)$ with positive cone $P$. For $x,y,z\in H$, by \eqref{eq:lambda-basic}, we have
$$
(z\circ x)^{-1}\cdot(z\circ y)=\lambda_z(x)^{-1}\cdot z^{-1}\cdot z\cdot\lambda_z(y)=\lambda_z(x^{-1}\cdot y).
$$
Thus, $z\circ x<z\circ y$ if and only if $\lambda_z(x^{-1}y)\in P$. Hence, $<$ is left-invariant for $\circ$ if and only if $\lambda_z(P)\subseteq P$ for all $z\in H$, which is equivalent to $\lambda_z(P)=P$ for all $z$, since $\lambda_{\inv z}=\lambda_z^{-1}$.
\par

For the remaining assertions, if $<$ is left-invariant for $\circ$, then $P=\{x \in H \mid 1< x\}$ is a positive cone for $(H,\circ)$ inducing $<$,  so that $P\circ P\subseteq P$ and $H=P\sqcup\inv{P}\sqcup\{1\}$. Since  $H=P\sqcup P^{-1}\sqcup\{1\}$, we get $\inv{P}=P^{-1}$.
\end{proof}

\begin{remark}\label{remark klein}
A subset $P$ can be a positive cone for both groups without being $\lambda$-invariant, in which case the two orders it induces differ. For instance, take $H=\Z\times\Z$, $\phi(a,b)=(-a,b)$ and $\beta(a,b)=b$. Then  Lemma~\ref{lemma construction} gives a skew brace with $(a,b)\circ(c,d)=(a+(-1)^bc,b+d)$. The additive group is $\Z\times \Z$ and the multiplicative group is the fundamental group of the Klein bottle. In this case, $P=\{(a,b)\mid b>0\text{ or }(b=0\text{ and }a>0)\}$ is a positive cone for both the groups. By \eqref{eq:lambda-basic}, the two orders coincide if and only if $P$ is $\lambda$-invariant, which is not the case here.
\end{remark}

In what follows, for a skew brace $(H, \cdot, \circ)$, we set $\LO(H, \cdot, \circ)=\LO_{\Lambda_H}(H,\cdot)$. If $\lambda$ is trivial, this is the usual space of left-orderings of the group.
\par

For a skew brace $(H, \cdot, \circ)$, let $\Omega(H)$ be the subgroup of the group $\mathrm{Sym}(H)$ of all permutations of $H$ generated by the left translations $L^\cdot_a:x\mapsto a\cdot x$ and $L^\circ_a:x\mapsto a\circ x$. Since $L^\circ_a=L^\cdot_a\lambda_a$, we have $\Omega(H)=L^\cdot(H)\rtimes\Lambda_H\cong(H,\cdot)\rtimes\Lambda_H$. This group acts transitively on $H$, and the stabiliser of $1$ is $\Lambda_H$. A left-ordering of $(H, \cdot, \circ)$ is precisely a total order on $H$ invariant under $\Omega(H)$.

\begin{proposition}\label{proposition necessary}
Let $(H, \cdot, \circ)$ be a left-orderable skew brace. Then the following assertions hold:
\begin{enumerate}[label=\textup{(\arabic*)}]
\item The groups $(H,\cdot)$, $(H,\circ)$, $\Lambda_H\cong(H,\circ)/\ker(\lambda)$ and $\Omega(H)$ are left-orderable.
\item Every element of $\Lambda_H$ of finite order is trivial. In particular, if $\Lambda_H$ is finite, then $H$ is a trivial skew brace.
\item If $(H,\cdot)$ or $(H,\circ)$ is infinite cyclic, then $H$ is a trivial skew brace.
\item If the positive cone $P$ of a left-ordering of $(H,\cdot,\circ)$ has a least element $e$, then $e\in\Fix(\lambda)$.
\end{enumerate}
\end{proposition}

\begin{proof}
The group $\Omega(H)$ acts faithfully on the totally ordered set $(H,<)$ by order-preserving bijections, and any such group is left-orderable \cite[Theorem 3.4.1]{MR1393199}. Since $(H, \cdot), \Lambda_H\leq\Omega(H)$, and $(H,\circ)$ embeds in $\Omega(H)$ via $a\mapsto L^\circ_a$, assertion (1) is proved. Note that an order-preserving bijection $\phi$ of finite order $k$ of a totally ordered set is the identity, since $x<\phi(x)$ would give $x<\phi(x)<\dots<\phi^k(x)=x$, and similarly for $\phi(x)<x$. This proves assertion (2). Each $\lambda_a$ is an order-preserving automorphism fixing $1$, and hence preserves the least element of $P$, which proves (4). If $(H,\cdot)\cong\Z$, then $\Aut(H,\cdot)=\{\pm1\}$ is finite, and (2) applies. If $(H,\circ)=\langle g\rangle\cong\Z$ with $g>1$, then $n\mapsto g^{\circ n}$ is an order-preserving isomorphism from $\Z$ onto $(H,<)$, by left-invariance under $\circ$. Each $\lambda_a$ is an order-preserving bijection of $(H,<)$ fixing $1$. Since an order-preserving bijection of $\Z$ preserves immediate successors, it is the identity if it fixes a point. Thus, each $\lambda_a=\mathrm{id}$, which proves assertion (3).
\end{proof}

A proper subgroup $G_0$ of a group $G$ is called \emph{left relatively convex} if there is a total order on $G/G_0$ that is invariant under left multiplication by $G$ \cite[Definition~1.3]{MR4243072}.

\begin{proposition}\label{proposition relative}
Let $H\neq1$ be a skew brace. The map $\omega\Lambda_H\mapsto\omega(1)$ is an $\Omega(H)$-equivariant bijection from $\Omega(H)/\Lambda_H$ onto $H$. Consequently, left-orderings of $(H, \cdot, \circ)$ are exactly the $\Omega(H)$-invariant total orders on $\Omega(H)/\Lambda_H$. In particular, $(H, \cdot, \circ)$ is left-orderable if and only if $\Lambda_H$ is left relatively convex in $\Omega(H)$.
\end{proposition}

\begin{proof}
This is immediate from the transitivity of the $\Omega(H)$-action on $H$ and the description of the stabiliser of $1$.
\end{proof}

We next present a range of examples.

\begin{example}\label{example main-examples(1)}
If $(H, \cdot, \cdot^{\mathrm{op}})$ is the almost trivial skew brace on a group $(H, \cdot)$, then $\lambda_a(b)=a^{-1}ba$, and hence $\LO(H, \cdot, \cdot^{\mathrm{op}})$ is the set $\BO(H, \cdot)$ of bi-orderings of $(H, \cdot)$. Consequently, the almost trivial skew brace $(H, \cdot, \cdot^{\mathrm{op}})$ is left-orderable if and only if the group $(H, \cdot)$ is bi-orderable.
\end{example}

\begin{example}\label{example main-examples(2)}
Consider the additive group $(\Z,+)$ of integers. If we define $x\circ y=x+(-1)^xy$, then  $(\Z,+,\circ)$ is a skew brace, where $(\Z,\circ)$ is the infinite dihedral group. Then $(\Z, +)$ is a bi-orderable group, $(\Z, \circ)$ is not a left-orderable group, and $(\Z,+,\circ)$ is not a left-orderable skew brace (by Proposition~\ref{proposition necessary}(1)).
\end{example}

\begin{example}\label{example main-examples(3)}
Let $(H,+,\circ)$ be the skew brace on $H=\Z\times\Z$ with $(a,b)\circ(c,d)=(a+(-1)^bc,b+d)$ from Remark \ref{remark klein}. Thus, $\lambda_{(a,b)}=\phi^b$ with $\phi(a,b)=(-a,b)$. Since $\phi$ is a non-trivial element of order 2, by Proposition~\ref{proposition necessary}(2), the skew brace $(H, +, \circ)$ is not left-orderable.
\end{example}

\begin{example}\label{example main-examples(4)}
Applying Lemma~\ref{lemma construction} to the group $H=\Q\times\Z$ with $\phi(a,b)=(-2a,b)$ and $\beta(a,b)=b$ gives a skew brace $(H, +, \circ)$ with $\Lambda_H=\langle\phi\rangle\cong\mathbb{Z}$ and $(H,\circ)=\mathbb{Q}\rtimes\mathbb{Z}$. The groups $(H,+)$, $(H,\circ)$, $\Lambda_H$ and $\Omega(H)=(\Q\times\Z)\rtimes\Z$ are all left-orderable, each being an extension of a left-orderable group by a left-orderable group. Suppose that $P$ is a positive cone with $\lambda_{(a, b)}(P)=P$ for all $(a, b) \in H$. Here $\lambda_{(0,1)}=\phi$, so $\phi(P)=P$. If $(1,0)\in P$, then $\phi(1,0)=(-2,0)\in P$. Consequently, $(1,0)+(1,0)+(-2,0)=(0,0)\in P$, a contradiction. If $(-1,0)\in P$, then $\phi(-1,0)=(2,0)\in P$. Thus, $(-1,0)+(-1,0)+(2,0)=(0,0)\in P$, a contradiction. Since one of $(1,0)$ and $(-1,0)$ must lie in $P$, no such $P$ exists, and hence $(H, +, \circ)$ is not a left-orderable skew brace. Thus, the converse of Proposition~\ref{proposition necessary}(1) fails.
\end{example}

\begin{example}\label{example main-examples(5)}
We now present a brace that does not admit a left- ordering, although its additive and multiplicative groups are both abelian and bi-orderable
\par
Consider $\mathbb{Z}_{(3)}=\{p/q\in\mathbb{Q} \mid 3\nmid q\}$, the ring of integers localized at 3. Let $$H=3\mathbb{Z}_{(3)}=\{3p/q \in \mathbb{Q} \mid 3\nmid q\}$$ be its unique maximal ideal. We define $$a\circ b=a+b+ab$$ for all $a, b \in H$. For $a=3p/q\in H$,  we have $1+a=(q+3p)/q$ and $3\nmid q+3p$, and hence $$\bar a :=-\frac{a}{1+a}\in H.$$ Associativity is easily checked, $0$ is the identity and $\bar a$ is the inverse of $a$, and hence $(H,\circ)$ is a group. Further, $(H,+,\circ)$ is a brace since
$$a\circ(b+c)=a+b+c+ab+ac=(a\circ b)-a+(a\circ c)$$ for all $a, b, c \in H$. Note that $(\mathbb{Q}_{>0}, \cdot)$ is a free abelian group on the set of all primes. Since $$(1+a)(1+b)=1+(a+b+ab)=1+a\circ b,$$ the map  $a\mapsto |1+a|$ is a homomorphism $(H,\circ)\to(\Q_{>0},\cdot)$. It is injective, since $|1+a|=|1+b|$ with $a\neq b$ forces $a+b=-2\notin H$. Hence, $(H,\circ)$ is a bi-orderable group. Explicitly, $a\prec b \iff |1+a|<|1+b|$ is such an order on $(H,\circ)$. 
On the other hand, the map $a\mapsto a/3$ is an isomorphism of $(H, +)$ onto $(\mathbb{Z}_{(3)}, +)$, which is a subgroup of the additive group of rational numbers. Since the usual ordering of the rationals is a bi-ordering, it follows that $(H, +)$ is a bi-orderable group.
\par
 We see that $\lambda_a(b)=-a+(a\circ b)=b+ab=(1+a)b$, and hence $\lambda_a$ is multiplication by $1+a$. Since $-3\in H$, the map $\lambda_{-3}$ is multiplication by $-2$. Suppose that $P$ is a positive cone of $(H,+)$ with $\lambda_a(P)=P$ for all $a \in H$. If we take  $b\in P$, then $\lambda_{-3}(b)=-2b\in P$, and hence $b+b+(-2b)=0\in P$, which is a contradiction. Hence, the brace $(H,+,\circ)$ is not left-orderable.
\end{example}

\begin{example}\label{example main-examples(6)}
 Applying Lemma~\ref{lemma construction} to $H=\Z \times \Z$ with $\phi(c,d)=(c,d+c)$ and $\beta(a,b)=a$ gives $(a,b)\circ(c,d)=(a+c,b+d+ac)$. This gives the brace $(H,+,\circ)$ with $\lambda_{(a,b)}(c,d)=(c,d+ac)$. The map $(a,b)\mapsto(a,b-\binom{a}{2})$ is an isomorphism $(H,\circ)\to \Z\times \Z$. We shall see in Example~\ref{example rigid} that $|\LO(H,+,\circ)|=4$.
\end{example}

\begin{example}\label{example main-examples(7)}
 For each $n \ge 2$, consider the ring $R_n=x\Q[x]/(x^{n+1})$, whose elements are polynomials $q_1x+q_2x^2+\dots+q_nx^n \in \Q[x]$, which have no 
constant terms and are multiplied modulo $x^{n+1}$. Clearly, $(R_n,+)\cong (\mathbb{Q}^n, +)$. We define $a\circ b=a+b+ab$ for all $a, b \in R_n$. Since $(1+a)(1+b)=1+a\circ b$, the map $a\mapsto 1+a$ identifies $(R_n,\circ)$ with the group of 1-units $1+xA$ of $A=\mathbb{Q}[x]/(x^{n+1})$ under multiplication. Since the truncated logarithm and exponential series give mutually inverse isomorphisms between the multiplicative group $1+xA$ and the additive group $xA=R_n$, we have $(R_n,\circ)\cong(\mathbb{Q}^n,+)$.  It is easy to see that $(R_n, +, \circ)$ is a brace with $\lambda_a(b)=b+ab$. Both groups are torsion-free abelian of rank $n$, and hence are bi-orderable. 
\par

Fix  $\varepsilon=(\varepsilon_1,\dots,\varepsilon_n)\in\{\pm1\}^n$. For a non-zero element $b=q_1x+q_2x^2+\dots+q_nx^n \in R_n$, let $k$ be the smallest index with $q_k\neq0$, so that $q_kx^k$ is the lowest degree term of $b$. We define $P_\varepsilon= \{b\in R_n  \mid \varepsilon_kq_k>0 \}$.  The elements $b$ and $-b$ have opposite lowest coefficients, and hence exactly one of them lies in $P_\varepsilon$. Also $0\notin P_\varepsilon$. Let $b,c\in P_\varepsilon$ have lowest terms of degrees $k$ and $l$. If $k<l$, then $b+c$ has the same lowest term as $b$. If $k=l$, the lowest coefficients have the same sign after multiplying by $\varepsilon_k$, so they do not cancel, and $b+c$ has degree $k$ term with $\varepsilon_k(q_k+q_k^{*})>0$, where $q_k^{*}$ is the lowest coefficient of $c$. Let $a\in R_n$. Since $a$ has no constant term, every term of $ab$ has degree at least $k+1$. This gives $$\lambda_a(b)=q_kx^k+(\text{terms of degree}>k),$$ which has the same lowest term as $b$, and hence $\lambda_a(P_\varepsilon)\subseteq P_\varepsilon$. The same holds for $\lambda_{\bar a}=\lambda_a^{-1}$, and hence $\lambda_a(P_\varepsilon)=P_\varepsilon$. Thus, $P_\varepsilon\in\mathrm{LO}(R_n, +, \circ)$, and different $\varepsilon$ give different orderings since they differ on some elements of $R_n$. 
\par

Let $P$ be a positive cone of $(R_n,+)\cong(\mathbb{Q}^n, +)$. Let $v\in P$ and $r=m/l$ with $m,l\ge1$. Suppose $w=rv$ were not in $P$. Then $-w\in P$, and hence $-lw=-mv\in P$. But $mv\in P$, and hence $0=mv+(-mv)\in P$, a contradiction. Hence, we have $rv\in P$.  Let $P\in\mathrm{LO}(R_n, + ,\circ)$, and let $b\neq0$ have lowest term $q_kx^k$. In $A=\mathbb{Q}[x]/(x^{n+1})$, we write $$b=x^k u \quad \textrm{and} \quad u=q_k+q_{k+1}x+\dots+q_nx^{n-k}.$$ Since $q_k\neq0$, the element $u$ is a unit of $A$. Put $a=q_ku^{-1}-1$. Its constant term is $q_k\cdot q_k^{-1}-1=0$, and hence $a\in R_n$, and $$\lambda_a(b)=(1+a)b=q_ku^{-1}\,x^ku=q_kx^k.$$ Since $\lambda_a(P)=P$, we get $b\in P\iff q_kx^k\in P$. This holds if and only if $\operatorname{sign}(q_k)\,x^k\in P$. Hence, $P$ is determined by the signs $\varepsilon_k$ for which $\varepsilon_kx^k\in P$, where $k=1,\dots,n$. Hence, we have $|\LO(R_n,+,\circ)|\le 2^n$. The first part of this example shows that all $2^n$ choices give left-orderings, and hence $|\mathrm{LO}(R_n, +, \circ)|=2^n$. The group $\mathbb{Q}^n$ on its own has a Cantor set of left-orderings for each $n\ge2$, yet the skew brace has only $2^n$ left-orderings.
\end{example}

\begin{example}\label{example main-examples(8)}
Let $p_1,\dots,p_n$ be distinct primes. Applying Lemma~\ref{lemma construction} to the additive group $H_n=\Q^n\times\Z$, $\phi(a_1,\dots,a_n,m)=(p_1a_1,\dots,p_na_n,m)$ and $\beta(a,m)=m$, we obtain the brace $(H_n, +, \circ)$. Writing $D=\mathrm{diag}(p_1,\dots,p_n)$, we have $(a,m)\circ(b,r)=(a+D^mb,\ m+r)$ and $\lambda_{(a,m)}=\phi^m$. We claim that $(H_n,\circ)\cong\mathbb{Q}^n\rtimes_D\mathbb{Z}$, where the generator of $\mathbb{Z}$ multiplies the $i$-th coordinate by $p_i$. The map $(a,m)\mapsto m$ is a surjective group homomorphism $(H_n,\circ)\to (\mathbb{Z}, +)$, whose kernel is $\mathbb{Q}^n\times\{0\}$. Since $(a,0)\circ(b,0)=(a+b,0)$, we have $(\mathbb{Q}^n\times\{0\},\circ)=(\mathbb{Q}^n,+)$. Since $(0,m)\circ(0,k)=(0,m+k)$, the map $m\mapsto(0,m)$ is a section of the preceding surjection, and hence  $(H_n,\circ)\cong\mathbb{Q}^n\rtimes_D\mathbb{Z}$.
\par

We note that both $(H_n,+)$ and $(H_n,\circ)$ have uncountably many left-orderings. The group $(H_n,+)$ is torsion-free abelian of rank $n+1 \ge 2$, and hence has uncountably many left-orderings. For the group $(H_n,\circ)$, note that it acts on $\R$ by $(a_1,\dots,a_n,m) \cdot x = a_1+p_1^mx$. Further, the stabiliser of a fixed irrational number $\xi$ is the subgroup $\{(a_1,\dots,a_n,0) \mid a_1=0\}\cong\mathbb{Q}^{n-1}$. Hence, we get a left-ordering on $(H_n,\circ)$ by declaring $g\in H_n$ positive if $g \cdot \xi>\xi$, or if $g \cdot \xi=\xi$ and $g$ is positive in a fixed ordering of the stabiliser of $\xi$. Distinct irrational numbers $\xi$ give distinct left-orderings of $(H_n,\circ)$, as the sign of $a_1+(p_1-1)\xi$ detects $\xi$ for $m=1$. We shall see in Example~\ref{example counts} that $|\LO(H_n,+,\circ)|=2^{n+1}(n+1)!$.
\end{example}

\begin{example}\label{example main-examples(9)}
 Applying Lemma~\ref{lemma construction} to $H=\Z[t,t^{-1}]$ with $\phi(f)=t \,f$ and $\beta(f)=f(1)$ gives $f\circ g=f+t^{f(1)}g$. This gives the skew brace $(H, +, \circ)$. Its additive group $(H,+)$ is free abelian with basis $\{t^k\}_{k\in\mathbb{Z}}$, so it has countably infinite rank. 
\par

 We claim that  $(H,\circ) \cong \mathbb{Z}\wr\mathbb{Z}$.   We have $\lambda_f(g)=t^{f(1)}g$ and $\bar f=-t^{-f(1)}f$. Since $\bar f(1)=-f(1)$, we have $f\circ\bar f=f+t^{f(1)}\big(-t^{-f(1)}f\big)=0$. Since $(f\circ g)(1)=f(1)+1^{f(1)}g(1)$, the map $\beta:(H,\circ)\to (\mathbb{Z}, +)$ is a surjective group homomorphism. Note that $\ker(\beta)=\{f \in H \mid f(1)=0\}=(t-1)\mathbb{Z}[t^{\pm1}]$. For $k\in \ker(\beta)$, we have $k\circ g=k+g$, and hence $(\ker(\beta),\circ)=(\ker(\beta),+)$. The constant polynomial $1$ has $\beta(1)=1$, and hence $m\mapsto 1^{\circ m}$ is an injective homomorphism $(\mathbb{Z}, +)\to(H,\circ)$, which is a section of $\beta$. Hence, we obtain $(H,\circ)=\ker(\beta)\rtimes\langle 1\rangle$. For $k\in \ker(\beta)$, since $\bar1=-t^{-1}$ and $(1+tk)(1)=1$, we get $1\circ k=1+tk$, and hence $$1\circ k\circ\bar1=(1+tk)+t\cdot(-t^{-1})=tk.$$ Thus, the generator 1 of $\langle 1\rangle $ acts on $ \ker(\beta) \cong\mathbb{Z}[t^{\pm1}]$ by multiplication by $t$, which shifts the basis $\{t^k\}_{k\in\mathbb{Z}}$. Therefore, we obtain $$(H,\circ)=\ker(\beta)\rtimes\langle 1\rangle \cong\mathbb{Z}[t^{\pm1}]\rtimes_t\mathbb{Z} \cong \Big(\bigoplus_{\mathbb{Z}}\mathbb{Z}\Big)\rtimes_t \mathbb{Z}=\mathbb{Z}\wr\mathbb{Z}.$$
\par

Fix a transcendental number $s>0$. Then the map $\mathrm{ev}_s: (H, +) \to (\mathbb{R}, +)$ given by $\mathrm{ev}_s(f)=f(s)$ is a group homomorphism. If $f\neq0$ and $f(s)=0$, then for large $N$, the polynomial $t^Nf \in\Z[t]$ has $s$ as a root, which implies that $s$ is an algebraic number, a contradiction. Hence, $\mathrm{ev}_s$ is an injective map. We define $P_s=\{f \in H \mid f(s)>0\}$. Then $P_s$  is a positive cone of $(H,+)$. The ordering induced by $P_s$ is  Archimedean, since $(H, +)$ embeds in $(\mathbb{R}, +)$. For $f \in P_s$, we have $(\lambda_g f)(s)=s^{g(1)}f(s)>0$, and hence $\lambda_g(P_s)=P_s$. By Proposition \ref{proposition cone}, we get $P_s\in\mathrm{LO}(H, +, \circ)$. If $0<s<s'$ are two transcendental numbers, we pick $p/q\in\mathbb{Q}$ such that $s<p/q<s'$ and $q>0$. Then $f=qt-p$ satisfies $f(s)<0<f(s')$, and hence $P_s\neq P_{s'}$. Since there are uncountably many transcendental numbers in the interval $(0,\infty)$, this gives uncountably many Archimedean left-orderings on the skew brace $(H, +, \circ)$.  Note that $\mathrm{LO}(H, +, \circ)$ is precisely the space of orderings on Laurent polynomials that are invariant under multiplication by $t$. These orderings were classified by Wang \cite[Theorem~4.3, Corollaries~4.4 and~4.5]{MR4739233}, where it was also shown that  $\mathrm{LO}(H, +, \circ)$ is a Cantor set, and its  Archimedean elements are exactly the cones $\pm P_s$ for transcendental numbers $s>0$.
\end{example}

\begin{proposition}\label{proposition constructions}
The following statements hold:
\begin{enumerate}[label=\textup{(\arabic*)}]
\item Sub-braces and direct products of left-orderable skew braces are left-orderable.
\item Let $I$ be an ideal of a skew brace $(H, \cdot, \circ)$. There is a left-ordering of $(H, \cdot, \circ)$ in which $I$ is convex if and only if there are a left-ordering of $(H/I,\cdot,\circ)$ and a left-ordering of $(I,\cdot)$ that is invariant under $\lambda_a|_I$ for all $a\in H$.
\end{enumerate}
\end{proposition}

\begin{proof}
If $(K, \cdot, \circ)$ is a sub-brace of a skew brace $(H, \cdot, \circ)$, then the restriction takes $\LO(H, \cdot, \circ)$ to $\LO(K, \cdot, \circ)$. For a family $(H_\alpha, \cdot_\alpha, \circ_\alpha)_{\alpha\in A}$ of skew braces, choose a well-ordering of the indexing set $A$ and take $P$ to consist of all non-trivial elements $(x_\alpha)$ in the direct product whose first non-trivial coordinate is positive. Since $\lambda$ acts coordinatewise on the direct product, it follows that $P$ is invariant. This proves assertion (1).
\par

For assertion (2), let $I$ be an ideal of a skew brace $(H, \cdot, \circ)$, and let $\pi:H\to H/I$ be the quotient map. Let $Q\in\LO(H/I, \cdot, \circ)$ and $R\in\LO_{\Lambda_H|_I}(I,\cdot)$. Put $P=\pi^{-1}(Q)\cup R$.  If $x\notin I$, then $\pi(x)\neq1$, and exactly one of $\pi(x),\pi(x)^{-1}$ lies in $Q$, so exactly one of $x,x^{-1}$ lies in $\pi^{-1}(Q) \subset P$. If $1\neq x\in I$, the same holds because of $R$, and hence $H= P \sqcup P^{-1} \sqcup \{ 1\}$. Let $x,y\in P$. If $x,y\in R$, then $xy\in R$. If $x\in\pi^{-1}(Q)$, then $\pi(xy)=\pi(x)\pi(y)$ with $\pi(y)\in Q\cup\{1\}$, so that $\pi(xy)\in Q$. If $x\in R$ and $y\in\pi^{-1}(Q)$, then $\pi(xy)=\pi(y)\in Q$. Thus, $P$ is a positive cone of $(H,\cdot)$. If $c_1<g<c_2$ with $c_1,c_2\in I$ and $g\notin I$, then $c_1^{-1}g\notin I$ and $c_1^{-1}g\in P$. This implies that $\pi(g)=\pi(c_1^{-1}g)\in Q$, and likewise $\pi(g)^{-1}=\pi(g^{-1}c_2)\in Q$, which is a contradiction. Thus,  $I$ is convex with respect to the left-ordering on $(H, \cdot)$ induced by $P$. Since $\pi\lambda_a=\lambda_{\pi(a)}\pi$ for all $a \in H$, we get $\lambda_a(\pi^{-1}(Q))=\pi^{-1}(Q)$, and also $\lambda_a(R)=R$ for all $a \in H$. Hence, we have $P \in \LO(H, \cdot, \circ)$. 
\par

Conversely,  suppose that $P\in\LO(H, \cdot, \circ)$ with $I$ convex. Then $P\cap I$ is a positive cone of $I$, invariant under $\lambda_a|_I$ as $\lambda_a(I)=I$. Let $x\in P\setminus I$. Then $x$ exceeds every $c\in I$, since $1<x<c$ would give $x\in I$ by convexity. Similarly, $x^{-1}$ lies below every $c\in I$, since $c<x^{-1}<1$ would give $x^{-1}\in I$. Hence, for $d\in I$, we get $x^{-1}<d$, that is, $1<xd$, and $xd\notin I$, so that $xd\in P\setminus I$. Hence, being an element of $P\setminus I$ depends only on the coset $xI=\pi(x)$. Thus, $Q=\pi(P\setminus I)$ satisfies $\pi^{-1}(Q)=P\setminus I$. If $x,y\in P\setminus I$, then $xy>x > 1$. Since $x$ exceeds all of $I$, we have $xy\in P\setminus I$, and hence $Q\cdot Q\subseteq Q$. For $x\notin I$, exactly one of $x,x^{-1}$ lies in $P\setminus I$, so exactly one of $\pi(x),\pi(x)^{-1}$ lies in $Q$, and $1\notin Q$. Thus, $Q$ is a positive cone of $H/I$, and it is invariant since $\lambda_{\pi(a)}(Q)=\pi(\lambda_a(P\setminus I))=Q$.
\end{proof}

Example~\ref{example main-examples(3)} shows that left-orderability of $I=\Z\times\{0\}$ and of $H/I$ does not imply that of $H$, so the class of left-orderable skew braces is not closed under extensions. The additional condition on $\lambda$ in Proposition~\ref{proposition constructions}(2) is the source of most of the differences from the group case.
\medskip

\section{An analogue of the Burns--Hale theorem}\label{section burns-hale}

In this section, we prove an analogue for skew braces of the Burns--Hale theorem \cite[Theorem 2]{MR0310046}, which was recalled in Section~\ref{section intro}.
\par

Let $(H, \cdot, \circ)$ be a skew brace. For a subset $S$ of $H$, let $\sg_\lambda(S)$ denote the subsemigroup of $(H,\cdot)$ generated by $\{\lambda_a(s)\mid a\in H,\,s\in S\}$. An element of $\sg_\lambda(S)$ involves only finitely many elements of $S$ and of $H$. The following is the analogue of the classical Ohnishi--Conrad criterion \cite{MR0106954, MR0049886}. By Proposition~\ref{proposition relative}, it is a reformulation of the corresponding criterion for relative convexity \cite[Definition~4, Condition (4.4)]{MR3889098}, whose proof is the same Ohnishi--Conrad argument. We give a proof in the present set-up, as it is used again in Section \ref{section bi}.

\begin{proposition}\label{proposition criterion}
A skew brace $(H, \cdot, \circ)$ is left-orderable if and only if for each finite subset $\{x_1,\dots,x_n\}$ of $H\setminus\{1\}$, there exist $\varepsilon_1,\dots,\varepsilon_n\in\{\pm1\}$ such that $1\notin\sg_\lambda(\{x_1^{\varepsilon_1},\dots,x_n^{\varepsilon_n}\})$.
\end{proposition}

\begin{proof}
Suppose that $P\in\LO(H, \cdot, \circ)$ and let $\{x_1,\dots,x_n\}$ be a finite subset of $H\setminus\{1\}$. We choose $\varepsilon_i \in\{\pm1\}$ such that $x_i^{\varepsilon_i}\in P$. Then the semigroup $\sg_\lambda(\{x_1^{\varepsilon_1},\dots,x_n^{\varepsilon_n}\})$ lies in $P$, which does not contain $1$.
\par

Conversely, consider the space $X=\{\pm1\}^{H\setminus\{1\}}$, which is compact by Tychonoff's theorem. For a finite subset $F$ of $H\setminus\{1\}$, let $\mathcal{U}_F$ be the set of those $\varepsilon\in X$ with $1\notin\sg_\lambda(\{x^{\varepsilon(x)}\mid x\in F\})$. This set depends only on the finitely many coordinates in $F$, and so it is closed, and it is non-empty by hypothesis. If $F\subseteq F'$, then $\sg_\lambda$ of the smaller set is contained in that of the larger set, that is, $\mathcal{U}_{F'}\subseteq\mathcal{U}_F$. Hence, $\mathcal{U}_{F_1\cup\dots\cup F_k}\subseteq\mathcal{U}_{F_1}\cap\dots\cap\mathcal{U}_{F_k}$, and the family $\{\mathcal{U}_F\}$ has the finite intersection property. By compactness of $X$, there is $\varepsilon\in X$ lying in each $\mathcal{U}_F$.
\par

Let $P=\{x^{\varepsilon(x)}\mid x\neq1\}$. An element $y$ of $\sg_\lambda(P)$ is a product of elements $\lambda_{a_j}(x_j^{\varepsilon(x_j)})$ for $1\leq j\leq r$, and hence lies in $\sg_\lambda(\{x^{\varepsilon(x)}\mid x\in F\})$ for a finite subset $F=\{x_1,\dots,x_r\}$ of $H\setminus\{1\}$. As $\varepsilon\in\mathcal{U}_F$, we get $y\neq1$, and hence $1\notin\sg_\lambda(P)$. We claim that $\sg_\lambda(P)=P$. Clearly $P\subseteq\sg_\lambda(P)$, as $\lambda_1=\mathrm{id}$. Let $y\in\sg_\lambda(P)$. Then $y\neq1$, and $y^{\varepsilon(y)}\in P$. If $\varepsilon(y)=-1$, then $y^{-1}\in P$, and $1=y\cdot y^{-1}\in\sg_\lambda(P)$, a contradiction. Hence, $y\in P$, which proves the claim. Consequently, $P\cdot P\subseteq P$ and $\lambda_a(P)\subseteq P$ for all $a$, and hence $\lambda_a(P)=P$ as $\lambda_a^{-1}=\lambda_{\inv a}$ for all $a \in H$. For $x\neq1$, we have $x^{\varepsilon(x)}\in P$, so that $H=P\cup P^{-1}\cup\{1\}$. If $z\in P\cap P^{-1}$, then $1=z\cdot z^{-1}\in P$, which is impossible. This proves that $P\in\LO(H, \cdot, \circ)$.

\end{proof}

Let $(K, \cdot, \circ)$ be a skew brace. A \emph{$K$-ordered group} is a group $L$ with a left-ordering and a group homomorphism $\rho:(K,\circ)\to\Aut(L)$ whose image preserves the ordering on $L$. If, in addition, $M$ is a left ideal of $(K, \cdot, \circ)$, a \emph{$K$-morphism} from $M$ to $L$ is a group homomorphism $\varphi:(M,\cdot)\to L$ with $$\varphi(\lambda_k(m))=\rho_k(\varphi(m))$$ for all $k \in K$ and $m \in M$. Here and below, a left ideal $M$ of $K$ is called \emph{finitely generated} if it is the left ideal of $K$ generated by a finite subset; it need not be finitely generated as a group.

\begin{theorem}\label{theorem  burns-hale}
For a skew brace $(H, \cdot, \circ)$, the following assertions are equivalent:
\begin{enumerate}[label=\textup{(\arabic*)}]
\item $(H, \cdot, \circ)$ is left-orderable.
\item Every finitely generated sub-brace of $(H, \cdot, \circ)$ is left-orderable.
\item For every finitely generated sub-brace $K$ of $(H, \cdot, \circ)$ and every non-trivial finitely generated left ideal $M$ of $K$, there is a homomorphism of skew braces $\varphi:K\to L$ with $L$ left-orderable and $\varphi(M)\neq1$.
\item For every such $K$ and $M$, there is a non-trivial $K$-morphism from $M$ to a $K$-ordered group $L$.
\end{enumerate}
\end{theorem}

\begin{proof}
We may assume that $H\neq1$. The implication (1)$\Rightarrow$(2) follows from Proposition~\ref{proposition constructions}(1). The implication (2)$\Rightarrow$(3) follows by taking $\varphi=\mathrm{id}_K$. For (3)$\Rightarrow$(4), the restriction of $\varphi$ to $M$ is a non-trivial $K$-morphism to $L$, where $\rho_k=\lambda_{\varphi(k)}$ for all $k \in K$.
\par

To prove (4)$\Rightarrow$(1), we use \cite[Theorem~5]{MR3889098}, which states that a subgroup $G_0$ of a group $G$ is left relatively convex if, for each non-empty finite subset $Y$ of $G\setminus G_0$, there is a proper left relatively convex subgroup of $\langle Y\rangle$ that contains $\langle Y\rangle\cap G_0$. We apply this result to $G=\Omega(H)$ and $G_0=\Lambda_H$. 
\par
Let $Y=\{L^\cdot_{g_i}\lambda_{a_i}\mid1\leq i\leq n\}$ be a non-empty finite subset of $\Omega(H)\setminus\Lambda_H$, where $g_i\neq1$ for all $i$. Let $K$ be the sub-brace of $(H, \cdot, \circ)$ generated by $\{g_i, a_i \mid 1 \le i \le n \}$, and let $M$ be the left ideal of $K$ generated by $\{g_i \mid 1 \le i \le n \}$. Then $M\neq1$, and by (4), there is a non-trivial $K$-morphism $f:M\to L$ to a $K$-ordered group $L$. Since $\ker(f)$ is a $\lambda_K$-invariant subgroup of $(M,\cdot)$, $f$ is non-trivial and $M$ is generated as a left ideal by the $g_i$, the subgroup $\ker(f)$ does not contain all $g_i$. Let $T=f(M)$, which is a $\rho(K)$-invariant subgroup of $L$. If $\lambda_k=\mathrm{id}$ on $M$ for some $k \in K$, then $\rho_kf(m)=f(\lambda_k(m))=f(m)$, and hence $\rho_k$ is the identity on $T$. Hence, the group $\Omega_0=L^\cdot(M)\rtimes\lambda_K$, where $\lambda_K=\{\lambda_k|_M\mid k\in K\}$, acts on $T$ by order-preserving bijections via $(L^\cdot_m\lambda_k)\cdot y=f(m)\rho_k(y)$. This is indeed well-defined. For, if $\lambda_k|_M=\lambda_{k'}|_M$, then $\lambda_{\inv{k'}\circ k}|_M=\mathrm{id}$, so that $\rho_{\inv{k'}\circ k}=\rho_{k'}^{-1}\rho_k$ is the identity on $T$. It is an action, since $f(m)\rho_k\big(f(m')\rho_{k'}(y)\big)=f(m\cdot\lambda_k(m'))\rho_{k\circ k'}(y)$. Every element of $\langle Y\rangle$ has the form $L^\cdot_m\lambda_k$ with $m\in M$ and $k\in K$, and hence maps $M$ onto itself. Restriction to $M$ therefore gives a group homomorphism $\langle Y\rangle\to\Omega_0$, which need not be injective, and we let $\langle Y\rangle$ act on $T$ through this homomorphism. The elements of $\langle Y\rangle$ have the stated form since $(L^\cdot_g\lambda_a)(L^\cdot_h\lambda_b)=L^\cdot_{g\cdot\lambda_a(h)}\lambda_{a\circ b}$ and $(L^\cdot_g\lambda_a)^{-1}=L^\cdot_{\lambda_{\inv a}(g^{-1})}\lambda_{\inv a}$, all $a_i$ lie in $K$, and $M$ is a $\lambda_K$-invariant subgroup containing all $g_i$. Let $S$ be the stabiliser of $1\in T$ in $\langle Y\rangle$. Since $\langle Y\rangle/S$ embeds equivariantly in $T$, the subgroup $S$ is left relatively convex in $\langle Y\rangle$. It is proper, since $(L^\cdot_{g_i}\lambda_{a_i})\cdot1=f(g_i)\neq1$ for some $i$. Finally, an element of $\langle Y\rangle\cap\Lambda_H$ has the form $\lambda_k$ for some $k\in K$, and it fixes $1\in T$, so that $\langle Y\rangle\cap\Lambda_H\subseteq S$.  Thus, the subgroup $\Lambda_H$ of $\Omega(H)$ is left relatively convex, and Proposition~\ref{proposition relative} gives (1).
\end{proof}

The proof above also works with $K=H$ throughout. Thus,  $(H, \cdot, \circ)$ is left-orderable if each of its non-trivial finitely generated left ideals has a non-trivial $H$-morphism to an $H$-ordered group.
\par

The following example shows that we cannot test only $M=K$, as we do for groups.

\begin{example}\label{example naive-BH}
Let $H=\Z \times \Z$ be equipped with the brace structure of Example~\ref{example main-examples(3)}. The map $(a,b)\mapsto b$ is a homomorphism onto the trivial brace $\Z$. A non-trivial sub-brace $K$ of $(H, +, \circ)$ either has non-trivial image under this homomorphism, in which case the restriction of this homomorphism to $K$ is a non-trivial homomorphism to the left-orderable trivial brace $\Z$, or is contained in $\Z\times\{0\}$, on which $\circ$ and $+$ coincide, in which case $K$ is itself a trivial left-orderable skew brace and the identity map of $K$ works. Hence, every non-trivial finitely generated sub-brace of $(H, +, \circ)$ has a non-trivial homomorphism to a left-orderable skew brace. However, $(H, +, \circ)$ is not left-orderable by Example~\ref{example main-examples(3)}. This is detected by Theorem~\ref{theorem  burns-hale} on the left ideal $M=\Z\times\{0\}$ of $(H, +, \circ)$. Note that $M$ is $\lambda$-invariant and is generated by $(1,0)$. Let $\varphi:H\to L$ be a homomorphism to a left-orderable skew brace $L$ and $Q\in\LO(L, \cdot, \circ)$, and put $u=\varphi(1,0)$ and $v=\varphi(0,1)$. Then $\lambda_v(u)=\varphi(\lambda_{(0,1)}(1,0))=\varphi(-1,0)=u^{-1}$. If $u\neq1$, then exactly one of $u,u^{-1}$ lies in $Q$, while $\lambda_v(Q)=Q$ forces $u\in Q$ if and only if $u^{-1}\in Q$, a contradiction. Thus, $u=1$, and hence $\varphi(M)=1$.
\end{example}

We note some consequences. We say that $(H, \cdot, \circ)$ is a \emph{residually left-orderable} skew brace if for each $x\neq1$, there is a homomorphism $\varphi$ of skew braces from $(H, \cdot, \circ)$ to a left-orderable skew brace such that $\varphi(x)\neq1$. Further, we say that $(H, \cdot, \circ)$ is a \emph{locally $\lambda$-indicable}  skew brace if for each finitely generated sub-brace $K$ and each non-trivial finitely generated left ideal $M$ of $K$, there is a non-zero homomorphism $f:(M,\cdot)\to(\R,+)$ such that for each $k\in K$, we have $f\, \lambda_k=c_kf$ for some real number $c_k>0$.

\begin{corollary}\label{corollary BH-consequences}
Every residually left-orderable skew brace is left-orderable, and every locally $\lambda$-indicable skew brace is left-orderable.
\end{corollary}

\begin{proof}
Let $(H, \cdot, \circ)$ be a skew brace. Let $K$ be a finitely generated sub-brace of $(H, \cdot, \circ)$, and $M$ a non-trivial finitely generated left ideal of $K$. Suppose that $(H, \cdot, \circ)$ is residually left-orderable. Choose $1\neq x\in M$ and a homomorphism $\varphi:H\to L$ to a left-orderable skew brace with $\varphi(x)\neq1$. Then $\varphi|_K:K\to L$ is a homomorphism of skew braces with $\varphi(M)\ni\varphi(x)\neq1$. The assertion now follows from Theorem~\ref{theorem  burns-hale}(3).
\par

Suppose that  $(H, \cdot, \circ)$ is a locally $\lambda$-indicable skew brace. Let $K$, $M$, $f$ and $c_k$ be as in the definition. Choose $m\in M$ with $f(m)\neq0$. Then $c_k=f(\lambda_k(m))/f(m)$ is uniquely determined, and
$$
c_{k\circ k'}f=f\, \lambda_{k\circ k'}=f\, (\lambda_k\, \lambda_{k'})=(c_k\,f) \, \lambda_{k'}=c_kc_{k'}f.
$$
Let $L=(\R,+)$ with its usual ordering. For each $k \in K$,  let $\rho_k:L \to L$ be multiplication by $c_k$. This gives a group homomorphism $\rho: (K, \circ) \to \Aut(L)$, whose image preserves the ordering on $L$. Thus, $L$ is a $K$-ordered group, and $f(\lambda_k(m))=c_kf(m)=\rho_kf(m)$, so that $f$ is a non-trivial $K$-morphism. The assertion now follows from Theorem~\ref{theorem  burns-hale}(4).
\end{proof}
\medskip

\section{Convex subgroups and the space of left-orderings}\label{section convex}

In this section, we study the space $\LO_\Lambda(G)$, which may be empty, for a group $G$ and a subgroup $\Lambda\leq\Aut(G)$. For a skew brace $(H, \cdot, \circ)$, we take $G=(H,\cdot)$ and $\Lambda=\Lambda_H$. If $P\in\LO_\Lambda(G)$, then the elements of $\Lambda$ are order-preserving automorphisms of $G$ for the order defined by $P$, and hence they map convex subgroups to convex subgroups.
\par

\begin{definition}
A left-ordering of $(H, \cdot, \circ)$ is called \emph{Archimedean} if it is Archimedean for $(H,\cdot)$.
\end{definition}

\begin{theorem}\label{theorem  holder}
Let $(H, \cdot, \circ)$ be a skew brace with an Archimedean left-ordering. Then there exist an order-preserving injective group homomorphism $f:(H,\cdot)\to(\R,+)$ and a  group homomorphism $c:(H,\circ)\to(\R_{>0}, \cdot)$ such that
$$
f(a\circ b)=f(a)+c(a)f(b)\qquad\text{for all }a,b\in H. 
$$
If moreover $f(H)$ is cyclic, then $c=1$. Conversely, every  subgroup $(A, +)$ of $(\R, +)$ with a map $c:A\to\R_{>0}$ such that $c(a)A=A$ and $c(a+c(a)b)=c(a)c(b)$ arises in this way.
\end{theorem}

\begin{proof}
We may assume that $H\neq1$. By H\"older's theorem (Section~\ref{section prelim}), there is an order-preserving injective group homomorphism $f:(H,\cdot)\to(\R,+)$. For each $a\in H$, the map $\lambda_a$ is an order-preserving automorphism of $(H,\cdot)$, and hence $f\lambda_af^{-1}$ is an order-preserving automorphism of the non-trivial subgroup $f(H)$ of $(\R, +)$. Such an automorphism is multiplication by some real number $c(a)>0$ depending on $a$, and hence $f\, \lambda_a=c(a)f$. Since $\lambda_{a\circ b}=\lambda_a\lambda_b$ for all $a, b \in H$, we get $c(a\circ b)f=c(a)c(b)f$. Since $f\neq0$, the map $c:(H,\circ)\to(\R_{>0}, \cdot)$ is a group homomorphism. Furthermore, we have $f(a\circ b)=f(a\cdot\lambda_a(b))=f(a)+f(\lambda_a(b))=f(a)+c(a)f(b)$ for all $a, b \in H$.
\par

Conversely, let $(A, +)$ be a subgroup of $(\R, +)$ and $c$ be as stated. We put $a\circ b=a+c(a)b$ for all $a, b \in A$. Taking $a=b=0$ in $c(a+c(a)b)=c(a)c(b)$ gives $c(0)=c(0)^2$, and hence $c(0)=1$. Furthermore, we have
$$
(a\circ b)\circ d=a+c(a)b+c(a+c(a)b)d=a+c(a)b+c(a)c(b)d=a\circ(b\circ d),
$$
the element $0$ is a two-sided identity, and $a\circ(-a/c(a))=0$, where $-a/c(a)\in A$ since $c(a)A=A$. Thus, $(A,\circ)$ is a group. Further, $a\circ(b+d)=a+c(a)b+c(a)d=(a\circ b)-a+(a\circ d)$, and therefore $(A,+,\circ)$ is a brace with $\lambda_a$ equal to multiplication by $c(a)>0$. Hence, the positive cone $A\cap\R_{>0}$ is $\lambda$-invariant and the corresponding ordering is Archimedean. Finally, if $f(H)=\Z\gamma$ is cyclic, then multiplication by $c(a)$ maps $\Z\gamma$ onto itself and preserves the ordering, so that it maps the least positive element $\gamma$ to itself, and hence $c(a)=1$.
\end{proof}

Example~\ref{example main-examples(9)} shows that $c$ need not be identically $1$, since $f=\mathrm{ev}_s$ and $c(g)=s^{g(1)}$ there.
\par

We shall use the following two standard constructions. For trivial $\Lambda$, the first is the convex extension of orderings \cite[Proposition~1.2.1]{RivasThesis}. See also \cite[Section~2.2]{MR3560661} and \cite[Proposition~3.1 and Lemma~3.2]{MR2653973}. The second is the flip of an ordering on a convex jump \cite[Example~1.2.3]{RivasThesis}; see also \cite[Section~4.2]{MR2653973}, \cite[Example~1.1]{MR2653523} and \cite[Lemma~2.8 and Definition~2.9]{MR2920992}, where the ordering on a convex jump is replaced by an arbitrary one. We include the proofs, since the $\Lambda$-invariance is the crucial additional point.

\begin{lemma}\label{lemma replacement}
Let $G$ be a group, $\Lambda\leq\Aut(G)$, and $P\in\LO_\Lambda(G)$. Let $D$ be a $\Lambda$-invariant convex subgroup for $P$, and let $R$ be a positive cone of $D$ that is $\Lambda$-invariant. Then the following assertions hold:
\begin{enumerate}
\item $(P\setminus D)\cup R\in\LO_\Lambda(G)$, and $D$ is convex in it. 
\item A subgroup of $D$ that is convex for $R$ is convex for $(P\setminus D)\cup R$, and a subgroup containing $D$ that is convex for $P$ remains convex for $(P\setminus D)\cup R$.
\item If $B\subsetneq A$ are $\Lambda$-invariant convex subgroups for $P$, then
$$
P_{A,B}=(P\setminus A)\cup\big((P\cap A)\setminus B\big)^{-1}\cup(P\cap B)
$$
is an element of $\LO_\Lambda(G)$ different from $P$, it agrees with $P$ off $A\setminus B$, and every convex subgroup for $P$ is convex for $P_{A,B}$.
\end{enumerate}
\end{lemma}

\begin{proof}
Set $P_1=(P\setminus D)\cup R$. If $x\notin D$, then $x^{-1}\notin D$, and exactly one of $x,x^{-1}$ lies in $P\setminus D$, and hence in $P_1$. If $1\neq x\in D$, then exactly one of $x,x^{-1}$ lies in $R$. Since $1\notin P_1$, we have $G=P_1\sqcup P_1^{-1}\sqcup\{1\}$. Let $x\in P\setminus D$. If $x<d$ for some $d \in D$, then $1<x<d$, and convexity gives $x\in D$. Thus, $x$ exceeds every $d\in D$ in the order of $P$. Similarly, $x^{-1}$ lies below every $d\in D$ in the order of $P$.
\par

Now, let $x,y\in P_1$. Then, we have the following cases:
\begin{itemize}
\item If $x,y\in D$, then $x,y\in R$ and $xy\in R\subseteq P_1$.
\item If $x\notin D$ and $y\in D$, then $x\in P\setminus D$, so $x^{-1}<y$ in the order of $P$, and left multiplying by $x$ gives $1<xy$. As $x\notin D$ and $y\in D$, we have $xy\notin D$. Hence, we have $xy\in P\setminus D$.
\item If $x\notin D$ and $y\notin D$, then $x,y\in P$, so $xy>x$ in the order of $P$. As $x$ exceeds all of $D$, so does $xy$, and thus $xy\in P\setminus D$.
\item If $x\in D$ and $y\notin D$, then $y\in P\setminus D$ exceeds $x^{-1}\in D$ in the order of $P$, so $xy\in P$, and $xy\notin D$.
\end{itemize}
Thus, $P_1$ is a positive cone. For $\phi\in\Lambda$, we have $\phi(D)=D$, $\phi(P)=P$ and $\phi(R)=R$, and hence $\phi(P_1)=P_1$.
\par

For $x,y\in D$, we have $x^{-1}y\in D$, so the order of $P_1$ on $D$ is that of $R$. For $g\notin D$ and $d\in D$, the element $d^{-1}g$ is outside $D$, where $P_1$ and $P$ agree, so $d<g$ in the order of $P_1$ if and only if $d<g$ in the order of $P$. By the above observation, an element $g\notin D$ therefore lies above all of $D$ in the order of $P_1$ if $g\in P$, and below all of $D$ if $g^{-1}\in P$. Hence no element outside $D$ lies between two elements of $D$, and $D$ is convex for $P_1$. This proves assertion (1).
\par

A subgroup of $D$ that is convex for $R$ is then convex for $P_1$, since $D$ is convex and the orders agree on $D$. Finally, let $E\supseteq D$ be convex for $P$, and suppose that $e_1<g<e_2$ in the order of $P_1$, with $e_1,e_2\in E$. If $e_1^{-1}g\in D$ or $g^{-1}e_2\in D$, then $g\in E$, as $D\subseteq E$. Otherwise, $e_1^{-1}g$ and $g^{-1}e_2$ lie in $P_1\setminus D=P\setminus D$, so that $e_1<g<e_2$ in the order of $P$, and thus $g\in E$. This proves assertion (2).
\par

First apply (1) with $D=A$ and $R=(P\cap A)^{-1}$, which is a $\Lambda$-invariant positive cone of $A$, the reverse of $P\cap A$. This gives $P'=(P\setminus A)\cup(P\cap A)^{-1}\in\LO_\Lambda(G)$. A subgroup is convex for an order if and only if it is convex for the reverse order, so every convex subgroup of $P$ contained in $A$ is convex for $R$, and hence for $P'$; and every convex subgroup of $P$ containing $A$ remains convex for $P'$. As the convex subgroups of $P$ form a chain containing $A$, all of them are convex for $P'$. In particular, $B$ is a $\Lambda$-invariant convex subgroup for $P'$. Now apply (1) to $P'$ with $D=B$ and $R=P\cap B$. Since $P'\setminus B=(P\setminus A)\cup\big((P\cap A)\setminus B\big)^{-1}$, this gives $P_{A,B}\in\LO_\Lambda(G)$, and by the same argument every convex subgroup for $P$ is convex for $P_{A,B}$. By construction, $P_{A,B}$ agrees with $P$ on $(G\setminus A)\cup B$ and reverses signs on $A\setminus B$. Since $B\subsetneq A$, there is $x\in A\setminus B$, and one of $x,x^{-1}$ lies in $P\cap(A\setminus B)$ but not in $P_{A,B}$. Thus, $P_{A,B}\neq P$, and hence assertion (3) is established.
\end{proof}

We call $P_{A,B}$ the \emph{flip} of $P$ between $A$ and $B$. For trivial $\Lambda$, it is well known that an isolated left-ordering has only finitely many convex subgroups \cite[Lemma~5.2(a)]{Linnell2006}. The following is the analogue for $\Lambda$-invariant orders, together with an embedding of the Cantor set, obtained from the use of flips as in \cite[Section~2]{MR2653523}.

\begin{theorem}\label{theorem  chain-cantor}
Let $G$ be a group, $\Lambda\leq\Aut(G)$, and $P\in\LO_\Lambda(G)$. If $G$ has infinitely many $\Lambda$-invariant convex subgroups for $P$, then there is a topological embedding of the Cantor set  into $\LO_\Lambda(G)$. In particular, $|\LO_\Lambda(G)|\geq2^{\aleph_0}$. Moreover, $P$ is not isolated in $\LO_\Lambda(G)$.
\end{theorem}

\begin{proof}
By Lemma \ref{lem:order-facts}, these infinitely many $\Lambda$-invariant convex subgroups of $G$ form an infinite chain. Such a chain contains a strictly monotone sequence $(C_j)_{j\in\N}$. Let $S_j$ be the larger of $C_j$ and $C_{j+1}$ minus the smaller. These sets are non-empty and pairwise disjoint. For a subset $T\subseteq\N$, let $P_T$ be obtained from $P$ by replacing $x$ by $x^{-1}$ for all $x\in P\cap\bigcup_{j\in T}S_j$ and keeping all other signs. Since the $S_j$ are disjoint, each $x$ lies in at most one of them. If $x$ lies in no $S_j$, then its sign in $P_T$ is that in $P$. If $x\in S_j$, then its sign in $P_T$ depends only on whether $j\in T$.  Let $T'\subseteq\N$ be a finite subset. Applying the flips of Lemma  \ref{lemma replacement}(3) one index at a time and using induction, we get $P_{T'} \in \LO_\Lambda(G)$ and all $C_j$ are convex for it.
\par
Fix a finite subset $F\subseteq G$. Since the sets $S_j$ are pairwise disjoint, only finitely many $S_j$ meet $F$. Thus, $T'=\{j\in T\mid S_j\cap F\neq\emptyset\}$ is finite, and $$P_T\cap F=P_{T'}\cap F.$$
We claim that $P_T\in \LO_\Lambda(G)$. If $x,y\in P_T$, take $F=\{x,y,xy\}$. Then $x,y\in P_{T'}$, and hence $xy\in P_{T'}$ since $P_{T'}$ is a positive cone. This implies that $xy\in P_T$. Next, for $x\neq1$, take $F=\{x,x^{-1}\}$. Exactly one of them lies in $P_{T'}$, and hence in $P_T$. Finally, for $\phi\in\Lambda$, we have $\phi(P)=P$, and $x\in S_j$ if and only if $\phi(x)\in S_j$. Thus, $x$ and $\phi(x)$ have the same sign under $P$, and their signs are reversed or kept together, and hence $\phi(P_T)=P_T$.
\par

Both the power set $2^{\N}$ of $\N$ and the set $\mathrm{LO}_\Lambda(G)\subseteq 2^G$ carry product topologies. We have a map $2^{\N} \to \mathrm{LO}_\Lambda(G)$ given by $T\mapsto P_T$. A map into a product space is continuous if and only if each coordinate is continuous. Here, the coordinate at $x$ means $x\in P_T$. If $x$ lies in no $S_j$, this does not depend on $T$ at all. If $x\in S_j$ for some $j$, it depends only on whether $j\in T$, which is one coordinate of $T$. Either way the coordinate is continuous, so the map is continuous.  Let $T\neq T''$, say $j\in T\setminus T''$. Since $S_j$ is non-empty and closed under inverses, it contains some $x\in P$. Then $x$ is reversed in $P_T$, but not in $P_{T''}$. This implies that $x\notin P_T$ and $x\in P_{T''}$, and therefore $P_T\neq P_{T''}$. A continuous injection from a compact space to a Hausdorff space is an embedding, and hence the Cantor set $2^{\N}$ embeds into $\LO_\Lambda(G)$.
\par

For the last assertion, if the sequence $(C_j)_{j\in\N}$ is increasing, let $E=\bigcup_jC_j$. If it is decreasing, let $E=\bigcap_jC_j$. By Lemma~\ref{lem:order-facts}, $E$ is a convex subgroup, and it is $\Lambda$-invariant since $\phi(\bigcup_jC_j)=\bigcup_j\phi(C_j)$ and similarly for intersections. Let $F\subseteq G$ be finite. In the increasing case, each element of $F\cap E$ lies in some $C_j$, so there is $j_0$ with $F\cap E\subseteq C_{j}$ for $j\geq j_0$, that is, $F\cap(E\setminus C_j)=\emptyset$. Then the flip $P_{E,C_j}$ of Lemma~\ref{lemma replacement}(3), which is defined since $C_j\subsetneq C_{j+1}\subseteq E$, agrees with $P$ on $F$ and differs from $P$. In the decreasing case, each element of $F\setminus E$ lies outside some $C_j$, and hence outside all later ones, so there is $j_0$ with $F\cap(C_j\setminus E)=\emptyset$ for $j\geq j_0$, and the flip $P_{C_j,E}$ agrees with $P$ on $F$ and differs from $P$. This proves that $P$ is not isolated in $\LO_\Lambda(G)$.
\end{proof}

We shall also use the fact that a torsion-free abelian group of rank at least $2$ has no isolated left-orderings. For finitely generated groups, this is due to Sikora \cite{MR2069015}, and in general it is \cite[Lemma~2.13]{MR2920992}. For trivial $\Lambda$, the following lemma is the standard way in which this fact is used. Compare \cite[Section~2]{MR2653523} and \cite[Proof of Proposition~1.2]{MR2920992} for bi-orderings of nilpotent groups.

\begin{lemma}\label{lemma tilt}
Let $G$ be a group, $\Lambda\leq\Aut(G)$, and $P\in\LO_\Lambda(G)$.  Let $C\subsetneq D$ be $\Lambda$-invariant convex subgroups for $P$ with $C$ normal in $D$. Suppose that $D/C$ is abelian of rank at least $2$ and that $\Lambda$ acts trivially on $D/C$. Then $P$ is not isolated in $\LO_\Lambda(G)$.
\end{lemma}

\begin{proof}
Let $\pi:D\to D/C$ be the quotient map. Since $C$ is convex and normal in $D$, a positive element of $D\setminus C$ lies above every element of $C$, so whether an element of $D\setminus C$ lies in $P$ depends only on its coset modulo $C$. Hence, $Q=\pi\big((P\cap D)\setminus C\big)$ is a positive cone of $D/C$ with $\pi^{-1}(Q)=(P\cap D)\setminus C$. In particular, $D/C$ is torsion-free. Since left-orderings and bi-orderings of an abelian group coincide, \cite[Lemma~2.13]{MR2920992} shows that $Q$ is not isolated in the space of left-orderings of $D/C$, as $D/C$ has rank at least $2$. Let $F\subseteq G$ be finite. Then there is a positive cone $Q_1\neq Q$ of $D/C$ that agrees with $Q$ on the finite set $\pi(F\cap D)\setminus\{1\}$. The set $R=(P\cap C)\cup\pi^{-1}(Q_1)$ is a positive cone of $D$, being the lexicographic combination of $P\cap C$ and $Q_1$. It is $\Lambda$-invariant, since $\Lambda$ preserves $P$ and $C$, and since $\pi(\phi(x))=\pi(x)$ for $\phi\in\Lambda$ and $x\in D$, as $\Lambda$ acts trivially on $D/C$. By Lemma~\ref{lemma replacement}(1), $P_1=(P\setminus D)\cup R$ belongs to $\LO_\Lambda(G)$. For $x\in F$, we have $x\in P_1$ if and only if $x\in P$. This is clear if $x\notin D$ or $x\in C$, and if $x\in D\setminus C$, then $x\in P_1\iff\pi(x)\in Q_1\iff\pi(x)\in Q\iff x\in P$. Finally, if $q\in Q_1\setminus Q$ and $x\in D$ with $\pi(x)=q$, then $x\in P_1$ and $x\notin P$, so that $P_1\neq P$. Hence, $P$ is not isolated in $\LO_\Lambda(G)$.
\end{proof}

As we shall see in Example~\ref{example rigid}, Navas's theorem has no literal analogue for skew braces. We now determine the exact boundary of the Cantor phenomenon.

\begin{definition}\label{definition  admissible}
An \emph{admissible pair} is a pair $(G,\Lambda)$, where $G$ is a torsion-free nilpotent group and $\Lambda\leq\Aut(G)$ is a subgroup for which there are subgroups $G=G_1\supseteq G_2\supseteq\dots\supseteq G_{m+1}=\{1\}$ with $\phi(x)x^{-1}\in G_{j+1}$ for all $\phi\in\Lambda$ and $x\in G_j$.
\end{definition}

\begin{lemma}\label{lemma nilpotent-admissible}
 If $(H, \cdot, \circ)$ is a left nilpotent skew brace with $(H,\cdot)$ torsion-free nilpotent, then $((H,\cdot),\Lambda_H)$ is an admissible pair with $G_j=H^j$.
\end{lemma}

\begin{proof}
For $a\in H$ and $b\in H^j$, we have $\lambda_a(b)b^{-1}=a*b\in H^{j+1}$ by the definition of $H^{j+1}$, and $H^{m+1}=1$ for some $m$ by left nilpotency. Moreover, each $H^j$ is a left ideal \cite{MR3957824}, so that $a*b\in H^j$, and hence $H^{j+1}\subseteq H^j$.
\end{proof}

\begin{example}\label{example quotient}
If $(G,\Lambda)$ is an admissible pair and $N$ is an isolated normal subgroup of $G$ invariant under $\Lambda$, then $(G/N,\bar\Lambda)$ becomes an admissible pair using the images of $G_j$ under the quotient map $G \to G/N$, where $\bar\Lambda\leq\Aut(G/N)$ is the group of automorphisms induced by $\Lambda$.
\end{example}

\begin{proposition}\label{proposition existence}
If $(G,\Lambda)$ is an admissible pair, then $\LO_\Lambda(G)\neq\emptyset$.
\end{proposition}

\begin{proof}
Let $1=Z_0\subset Z_1\subset\dots\subset Z_c=G$ be the upper central series of $G$. Its terms are characteristic, hence normal and $\Lambda$-invariant. By Lemma \ref{lemma roots isolated subgroup}(3), its quotients $A_i=Z_{i+1}/Z_i$ are torsion-free abelian. Further, each $\phi\in\Lambda$ induces an automorphism $\bar\phi$ of $A_i$.
\par

Suppose that each $A_i$ has a positive cone $Q_i$ with $\bar\phi(Q_i)=Q_i$ for all $\phi\in\Lambda$. For $x\neq1$, let $i(x)$ be the index with $x\in Z_{i(x)+1}\setminus Z_{i(x)}$, and let $P$ be the set of $x\neq1$ with $xZ_{i(x)}\in Q_{i(x)}$. Since $i(x^{-1})=i(x)$, exactly one of $x,x^{-1}$ lies in $P$. Let $x,y\in P$ with $i=i(x)$ and $j=i(y)$. If $i<j$, then $x\in Z_j$, and since $Z_j$ is normal, $xyZ_j=yZ_j$, so that $xy\in P$; the case $j<i$ is symmetric; and if $i=j$, then the image of $xy$ in $A_i$ lies in $Q_i$, so that $xy\notin Z_i$ and $xy\in P$. Since each $\phi\in\Lambda$ preserves every $Z_i$ and maps $xZ_i$ to $\bar\phi(xZ_i)$, we get $\phi(P)=P$. Hence, $P\in\LO_\Lambda(G)$, and it suffices to find the positive cones $Q_i$ for  $A_i$.
\par

Fix an $i$ and put $V=A_i\otimes_\Z\Q$, which contains $A_i$ as $A_i$ is torsion-free, and on which each $\bar\phi$ extends to a linear map. It suffices to find a $\Lambda$-invariant positive cone of $V$, and to intersect it with $A_i$.
\par

Define $V^{(1)}=V$, and let $V^{(s+1)}$ be the span of all $(\bar\phi-1)v$ with $\phi\in\Lambda$ and $v\in V^{(s)}$. If $V^{(s)}$ is $\Lambda$-invariant, then $V^{(s+1)}\subseteq V^{(s)}$, and $V^{(s+1)}$ is $\Lambda$-invariant, since $\bar\psi(\bar\phi-1)v=(\bar\psi\bar\phi\bar\psi^{-1}-1)\bar\psi v$ for $\psi\in\Lambda$. By induction, all $V^{(s)}$ are $\Lambda$-invariant, they decrease, and $\Lambda$ acts trivially on each $V^{(s)}/V^{(s+1)}$. By linearity, $V^{(m+1)}$ is spanned by the elements $(\bar\phi_m-1)\cdots(\bar\phi_1-1)\bar b$ with $\phi_s\in\Lambda$ and $b\in Z_{i+1}$, where $\bar b$ is the image of $b$ in $A_i$. Put $y_0=b$ and $y_s=\phi_s(y_{s-1})y_{s-1}^{-1}$. By induction, $y_s\in G_{s+1}$, as $(G,\Lambda)$ is admissible, and $y_s\in Z_{i+1}$, as $Z_{i+1}$ is a $\Lambda$-invariant subgroup. Moreover, the image of $y_s$ in $A_i$ is $(\bar\phi_s-1)\cdots(\bar\phi_1-1)\bar b$. Since $y_m\in G_{m+1}=1$, we conclude that $V^{(m+1)}=0$.

Now, fix a positive cone on each $\Q$-vector space $V^{(s)}/V^{(s+1)}$. It is $\Lambda$-invariant, as $\Lambda$ acts trivially. For $0\neq v\in V$, let $s$ be maximal with $v\in V^{(s)}$, and declare $v$ positive if its image in $V^{(s)}/V^{(s+1)}$ is positive. As in the reduction step, this defines a positive cone of $V$, and it is $\Lambda$-invariant since every $V^{(s)}$ is $\Lambda$-invariant and $\Lambda$ acts trivially on the quotients. This completes the proof.
\end{proof}

\begin{lemma}\label{lemma trivial-on-jumps}
Let $(G,\Lambda)$ be an admissible pair and $P\in\LO_\Lambda(G)$. Then the following assertions hold:
\begin{enumerate}
\item Each convex subgroup for $P$ is $\Lambda$-invariant.
\item For each jump $(C,D)$, the group $\Lambda$ acts trivially on $D/C$.
 \end{enumerate}
\end{lemma}

\begin{proof}
Let $C$ be a convex subgroup of $G$ for $P$ and $\phi\in\Lambda$. As $\phi(C)$ is convex, by Lemma \ref{lem:order-facts}(1), it is comparable with $C$. Suppose that $\phi(C)\neq C$. Replacing $\phi$ by $\phi^{-1}$ if necessary, we can assume that $C\subsetneq\phi(C)$, so that $\phi^i(C)\subsetneq\phi^{i+1}(C)$ for all $i \ge 0$. Choose $x_0\in\phi(C)\setminus C$ and put $x_{i+1}=\phi(x_i)x_i^{-1}$ for each $i \ge 0$. We claim that $x_i\in\phi^{i+1}(C)\setminus\phi^i(C)$. Indeed, this is so for $i=0$, and then $\phi(x_i)\in\phi^{i+2}(C)\setminus\phi^{i+1}(C)$ with $x_i\in\phi^{i+1}(C)$, so that $x_{i+1}\in\phi^{i+2}(C)\setminus\phi^{i+1}(C)$. In particular, $x_i\neq1$ for all $i \ge 0$. Since $(G,\Lambda)$ is an admissible pair and $x_0 \in G=G_1$, induction gives $x_i\in G_{i+1}$ for all $i$. In particular, $x_m \in G_{m+1}=\{1\}$, which is a contradiction. Hence, we have $\phi(C)= C$ for all  $\phi\in\Lambda$, that is, $C$ is $\Lambda$-invariant. This proves assertion (1).
\par

Let $(C,D)$ be a jump. As recalled in Section~\ref{section prelim}, the left-ordering of the nilpotent group $G$ defined by $P$ is Conradian. Hence, $C$ is normal in $D$ and there is an order-preserving injective group homomorphism $f:D/C\to (\R, +)$. Let $\phi \in \Lambda$ be arbitrary. By (1), $\phi$ preserves both $C$ and $D$, and hence it induces an order-preserving automorphism $\bar\phi$ of $D/C$. Thus, $f\bar\phi f^{-1}$ is an order-preserving automorphism of the non-trivial subgroup $f(D/C)$ of $(\R, +)$. By H\"older's theorem \cite{Holder}, it is multiplication by some $c>0$, and hence $f(\bar\phi(\bar y))=c\,f(\bar y)$ for all $y\in D$. Take $x\in D\setminus C$, put $x_0=x$, and let $x_{i+1}=\phi(x_i)x_i^{-1}$, which lies in $D$. We have $$f(\bar x_{i+1})=f(\bar\phi(\bar x_i))-f(\bar x_i)=(c-1)f(\bar x_i),$$
and hence $f(\bar x_i)=(c-1)^if(\bar x)$. Since $(G,\Lambda)$ is an admissible pair, as in assertion (1), we obtain $x_m\in G_{m+1}=\{1\}$, and hence $(c-1)^mf(\bar x)=0$. Since $x\notin C$, we have $\bar x\neq1$ and $f(\bar x)\neq0$. Hence, we must have $c=1$. This gives $f(\bar\phi(\bar y))=f(\bar y)$ for all $y\in D$. Since $f$ is injective, we obtain $\bar\phi=\mathrm{id}$, which is assertion (2).
\end{proof}

\begin{definition}\label{definition  rigid}
Let $(G,\Lambda)$ be an admissible pair. A \emph{rigid series} of length $n$ is a series $1=C_0\subsetneq C_1\subsetneq\dots\subsetneq C_n=G$ of $\Lambda$-invariant isolated normal subgroups of $G$ such that for each $i$, the group $C_i/C_{i-1}$ is torsion-free abelian of rank one, central in $G/C_{i-1}$ and with trivial $\Lambda$-action, and for each $2\leq i\leq n$, the action of $\Lambda$ on $C_i/C_{i-2}$ is non-trivial.
\end{definition}

\begin{lemma}\label{E torsion free}
Let $E$ be a torsion-free nilpotent group with an abelian normal subgroup $L$ of rank one such that $E/L$ is abelian of rank one, and let $u\in E$ be such that $uL$ has infinite order in $E/L$. Suppose that $L$ is central or that $u$ is central. Then $E$ is abelian of rank $2$.
\end{lemma}

\begin{proof}
Since $E/L$ has rank one, every $e\in E$ has a power $e^k=\ell u^l$ with $k\geq1$, $\ell\in L$ and $l\in\Z$. Any two elements of $L\langle u\rangle$ commute, as $L$ is abelian and $u$ commutes with $L$ under either hypothesis. Hence any $e,e'\in E$ have commuting powers, and so $e$ and $e'$ commute by Lemma~\ref{lemma roots isolated subgroup}(2). Thus $E$ is abelian, and it has rank $2$ since $L$ and $E/L$ have rank one.
\end{proof}

\begin{lemma}\label{lemma rigid-ideals}
Let $(C_i)$ be a rigid series of an admissible pair $(G,\Lambda)$. Then every $\Lambda$-invariant isolated subgroup of $G$ is one of the $C_i$.
\end{lemma}

\begin{proof}
First let $J\neq1$ be an invariant isolated subgroup. We claim that $C_1\subseteq J$. Let $j$ be minimal with $J\cap C_j\neq1$, and let $1\neq u\in J\cap C_j$. Suppose that $j\geq2$. Then $u\notin C_{j-1}$. For $\phi\in\Lambda$, we have $\phi(u)u^{-1}\in J$, and also $\phi(u)u^{-1}\in C_{j-1}$ by the triviality of the action on $C_j/C_{j-1}$. Thus, $\phi(u)=u$. Let $E=C_j/C_{j-2}$, which is torsion-free nilpotent by Lemma~\ref{lemma roots isolated subgroup}(3), as $C_{j-2}$ is isolated and normal. Let $L=C_{j-1}/C_{j-2}$, and let $\bar u$ be the image of $u$ in $E$. The group $E/L\cong C_j/C_{j-1}$ is torsion-free abelian of rank one, and $\bar uL\neq L$ as $u\notin C_{j-1}$. Hence, every $e\in E$ has a power $e^k$, with $k\geq1$, of the form $\ell\bar{u}^l$ with $\ell\in L$ and $l\in\Z$. Since $\Lambda$ acts trivially on $L$ and fixes $\bar u$, we have $\phi(e)^k=e^k$, and so $\phi(e)=e$ by Lemma~\ref{lemma roots isolated subgroup}(1). Thus, $\Lambda$ acts trivially on $E$, contradicting rigidity. Hence, we have $j=1$. As $C_1$ has rank one, for each $x\in C_1$ there is $k\geq1$ with $x^k\in\langle u\rangle\subseteq J$. Hence, $x\in J$ since $J$ is isolated.
\par

Now let $J$ be any invariant isolated subgroup, and let $i$ be maximal with $C_i\subseteq J$. If $J\neq C_i$, then $J/C_i$ is a non-trivial invariant isolated subgroup of $G/C_i$. Since $(C_k/C_i)_{k\geq i}$ is a rigid series of $(G/C_i, \bar{\Lambda})$, the claim gives $C_{i+1}\subseteq J$, a contradiction.
\end{proof}

The proof of the next result follows the strategy of Rivas's proofs for Conradian orderings \cite[Theorems~A and~B]{MR2653523}.

\begin{proposition}\label{proposition isolated-gives-rigid}
Let $(G,\Lambda)$ be an admissible pair and let $P$ be an isolated point of $\LO_\Lambda(G)$. Then the convex subgroups of $G$ for $P$ form a rigid series of $(G,\Lambda)$.
\end{proposition}

\begin{proof}
By Lemma~\ref{lemma trivial-on-jumps}, all convex subgroups are invariant. By Theorem~\ref{theorem  chain-cantor}, there are finitely many of them, say $1=C_0\subsetneq\dots\subsetneq C_n=G$. Each $(C_{i-1},C_i)$ is a jump with trivial action and abelian quotient. By Lemma~\ref{lemma tilt}, each quotient has rank one. We now proceed by induction on $n$, the case $n=0$ being trivial.
\par

Let $n\geq1$. The centre $Z=Z(G)$ is non-trivial and characteristic. Choosing $j$ maximal with $Z\cap G_j\neq1$ and $1\neq z\in Z\cap G_j$, we get $\phi(z)z^{-1}\in Z\cap G_{j+1}=1$ for all $\phi\in\Lambda$. Hence, $z$ is central and $\Lambda$-fixed. Let $s$ be such that $z\in C_s\setminus C_{s-1}$. We claim that $s=1$.
\par

Suppose that $s\geq2$. Put $A=C_{s-2}$, $B=C_{s-1}$ and $D=C_s$. First we show that $A$ is normal in $D$. Let $g\in D$. Since $D/B$ has rank one and $zB\neq B$, there are $k\geq1$ and $l\in\Z$ with $g^k=bz^l$ for some $b\in B$. Since $(B,D)$ is a jump of the Conradian ordering $P$, the subgroup $B$ is normal in $D$. Let $\alpha$ be the restriction to $B$ of conjugation $x\mapsto gxg^{-1}$, and let $f:B\to\R$ be the homomorphism with kernel $A$ from the jump $(A,B)$. Since $z$ is central and $\R$ is abelian, $f\, \alpha^k=f$. Consider the linear operator $\mathcal{M}:\mathrm{Hom}(B,\R) \to \mathrm{Hom}(B,\R)$ given by $\mathcal{M} h=h\,\alpha-h$. Then $(\mathcal{M}h)(x)=h(\alpha(x)x^{-1})$. Iterating, $(\mathcal{M}^th)(x)=h(\delta^t(x))$, where $\delta(x)=\alpha(x)x^{-1}=[g,x]$, with the convention $[g,x]=gxg^{-1}x^{-1}$. Since $D$ is nilpotent, $\mathcal{M}^t=0$ for large $t$. Then $0=(1+\mathcal{M})^kf-f=\big(k+\binom{k}{2}\mathcal{M}+\cdots+\mathcal{M}^{k-1}\big)\mathcal{M}f$, and the operator in parentheses is invertible. Hence, $\mathcal{M}f=0$, that is, $f\, \alpha=f$. Taking kernels, we get $\alpha^{-1}(A)=A$, which proves that $g$ normalises $A$.
\par

Now $A$ is convex, hence isolated and normal in $D$. Hence, $E=D/A$ is torsion-free nilpotent by Lemma~\ref{lemma roots isolated subgroup}(3). The subgroup $L=B/A$ is normal and abelian of rank one, as it embeds in $\R$ via $f$. Note that $E/L\cong D/B$ has rank one and $\bar z$ is central in $E$ with $\bar zL$ of infinite order, since $z\notin B$ and $D/B$ is torsion-free. By Lemma~\ref{E torsion free}, applied with $u=\bar z$, the group $E$ is abelian of rank two. Further, $\Lambda$ acts trivially on $L$ and fixes $\bar z$, and hence acts trivially on $E$ by unique roots. Now Lemma~\ref{lemma tilt}, applied to $A\subset D$, contradicts the assumption that $P$ is isolated. This proves the claim $s=1$.
\par

Hence, $z\in C_1$. Each $x\in C_1$ satisfies $x^k=z^l$ for some $k\geq1$, so $x^k$ is central and $\phi(x)^k=z^l=x^k$ for all $\phi\in\Lambda$. By Lemma~\ref{lemma roots isolated subgroup}(2) and~(1), $C_1$ is central and fixed by $\Lambda$. Let $\pi\colon G\to\bar G=G/C_1$. Then $(\bar G,\bar\Lambda)$ is admissible by Example~\ref{example quotient}. Since $C_1$ is convex and normal, the converse part of the proof of Proposition~\ref{proposition constructions}(2) shows that $\bar P=\pi(P\setminus C_1)\in\LO_{\bar\Lambda}(\bar G)$, with $\pi^{-1}(\bar P)=P\setminus C_1$, so that the convex subgroups of $\bar P$ are exactly the images $C_i/C_1$, $i\geq1$. We claim that $\bar P$ is isolated. Since $P$ is isolated, there is a finite set $F\subseteq G$ such that $P$ is the only element of $\LO_\Lambda(G)$ that agrees with $P$ on $F$. Let $\bar Q\in\LO_{\bar\Lambda}(\bar G)$ agree with $\bar P$ on $\pi(F\setminus C_1)$, and set $Q=\pi^{-1}(\bar Q)\cup(P\cap C_1)$. The proof of Proposition~\ref{proposition constructions}(2) applies verbatim and shows that $Q\in\LO_\Lambda(G)$. As $Q$ agrees with $P$ on $F$, we have $Q=P$, and hence $\bar Q=\bar P$. By induction, $(C_i/C_1)_{i\geq1}$ is a rigid series for $(\bar G,\bar\Lambda)$. Since $C_1$ is isolated and normal, each $C_i$ is a $\Lambda$-invariant isolated normal subgroup of $G$, and the induction gives all conditions on $C_i/C_{i-1}$ for $i\geq2$ and the non-triviality of the action on $C_i/C_{i-2}$ for $i\geq3$. The conditions on $C_1$ were proved above. If $n\geq2$, then $C_2$ is abelian of rank two by Lemma~\ref{E torsion free}, applied with the central subgroup $L=C_1$, and if $\Lambda$ acted trivially on $C_2$, then Lemma~\ref{lemma tilt} applied to $1\subsetneq C_2$ would contradict the isolation of $P$. Hence, the series is rigid.
\end{proof}

\begin{theorem}\label{theorem  admissible}
Let $(G,\Lambda)$ be an admissible pair. Then $\LO_\Lambda(G)\neq\emptyset$, and the following statements are equivalent:
\begin{enumerate}[label=\textup{(\arabic*)}]
\item $\LO_\Lambda(G)$ has an isolated point.
\item $\LO_\Lambda(G)$ is finite.
\item $(G,\Lambda)$ has a rigid series.
\item The $\Lambda$-invariant isolated (not necessarily normal) subgroups of $G$ form a finite chain.
\end{enumerate}
If $n$ is the length of the chain in (4), then $|\LO_\Lambda(G)|=2^n$, and each left-ordering has the chain as its set of convex subgroups. If these conditions fail and $G$ is countable, then $\LO_\Lambda(G)$ is homeomorphic to the Cantor set.
\end{theorem}

\begin{proof}
Non-emptiness is Proposition~\ref{proposition existence}. Next, (1)$\Rightarrow$(3) is Proposition~\ref{proposition isolated-gives-rigid}, and (3)$\Rightarrow$(4) is Lemma~\ref{lemma rigid-ideals}, while (2)$\Rightarrow$(1) holds since a finite non-empty Hausdorff space has isolated points.
\par

We prove (4)$\Rightarrow$(2) and the count. Let $\mathcal{C}$ be the chain in (4), of length $n$, and let $P\in\LO_\Lambda(G)$. By Lemma~\ref{lemma trivial-on-jumps}(1) and Lemma~\ref{lem:order-facts}(3), the convex subgroups of $P$ are $\Lambda$-invariant and isolated, and hence they lie in $\mathcal{C}$. For a jump $(C,D)$, the group $D/C$ is abelian, as $P$ is Conradian, and $\Lambda$ acts trivially on it by Lemma~\ref{lemma trivial-on-jumps}(2). If it had rank at least $2$, then the preimages in $D$ of two distinct isolated rank-one subgroups of $D/C$ would be incomparable $\Lambda$-invariant isolated subgroups of $G$, since $D$ is isolated in $G$; this is excluded. Hence, $D/C$ has rank one, and no element of $\mathcal{C}$ lies strictly between $C$ and $D$, since such an element $J$ would give a non-trivial proper isolated subgroup $J/C$ of the rank-one torsion-free abelian group $D/C$. Hence, as the chain of convex subgroups of $P$ is finite and contains $1$ and $G$, the convex subgroups of $P$ are exactly the members of $\mathcal{C}$. As a rank-one torsion-free abelian group has exactly two orders, $P$ is determined by a sign for each of the $n$ jumps, so that $|\LO_\Lambda(G)|\leq2^n$. As $\LO_\Lambda(G)\neq\emptyset$, the flips of Lemma~\ref{lemma replacement} give all $2^n$ choices of signs.
\par

If the conditions fail, then $\LO_\Lambda(G)$ is non-empty, compact and without isolated points, and is metrisable if $G$ is countable, and so it is a Cantor set.
\end{proof}

We note that  Ch\'ercoles Cuesta \cite{ChercolesCuesta} has recently obtained a similar finite-or-uncountable dichotomy for Conradian left-preorders of groups, including a count of the preorders relative to a fixed subgroup in the finite case.
\par

For a skew brace $(H, \cdot, \circ)$, we call a $\Lambda_H$-invariant isolated subgroup of $(H,\cdot)$ an \emph{isolated left ideal} of $(H, \cdot, \circ)$. If $(H,\cdot,\circ)$ is left nilpotent with $(H,\cdot)$ torsion-free nilpotent, then the pair $((H,\cdot),\Lambda_H)$ is admissible by Lemma~\ref{lemma nilpotent-admissible}, and hence Theorem~\ref{theorem  admissible} gives the following result.

\begin{theorem}\label{theorem  cantor}
Let $(H, \cdot, \circ)$ be a countable left nilpotent skew brace such that $(H,\cdot)$ is torsion-free nilpotent. Then $\LO(H, \cdot, \circ)\neq\emptyset$, and precisely one of the following statements holds:
\begin{enumerate}[label=\textup{(\arabic*)}]
\item The isolated left ideals of $(H, \cdot, \circ)$ form a finite chain with respect to inclusion. Furthermore, $|\LO(H, \cdot, \circ)|=2^n$, where $n$ is the length of the chain.
\item The space $\LO(H, \cdot, \circ)$ is homeomorphic to the Cantor set.
\end{enumerate}
\end{theorem}

For a trivial skew brace, $\Lambda_H=1$ and so every isolated subgroup is an isolated left ideal. If such subgroups form a finite chain of length $n$ and $n\geq2$, then the rigid series of Theorem~\ref{theorem  admissible}, which equals this chain by Lemma~\ref{lemma rigid-ideals}, would have $\Lambda_H$ acting non-trivially on $C_2$, which is impossible. Hence,  $n\leq1$, in which case $(H,\cdot)$ is trivial or abelian of rank one. Thus, we recover the result of Navas \cite{MR2766228}.

\begin{corollary}\label{corollary navas}
The space of left-orderings of a non-trivial countable torsion-free nilpotent group that is not rank-one abelian is homeomorphic to the Cantor set.
\end{corollary}

For trivial $\Lambda$, our argument reduces to that of Rivas \cite{MR2653523} for Conradian orderings, combined with the Conradian property recalled in Section~\ref{section prelim}. See also Rivas and Tessera \cite{MR3460331}, who proved that the space of left-orderings of a countable virtually solvable group is finite or a Cantor set.
\par

For a group $G$, the left-orderings of the almost trivial skew brace on $G$ are the bi-orderings of $G$, and $\Lambda_H$ is the group of inner automorphisms of $G$. If $G$ is nilpotent, then this skew brace is left nilpotent, since $\lambda_a(b)b^{-1}=a^{-1}bab^{-1}$ lies in $\gamma_{n+1}(G)$ for all $b\in\gamma_n(G)$. Hence, Theorem~\ref{theorem  admissible} applies to bi-orderings of countable torsion-free nilpotent groups. If $(C_i)$ were a rigid series of length $n\geq2$ in this case, then $G/C_{n-2}$ would be abelian by Lemma~\ref{E torsion free}, applied with $L=C_{n-1}/C_{n-2}$, and the inner automorphisms of $G$ would act trivially on it, contradicting rigidity. Hence, $n\leq1$, and the space of bi-orderings is a Cantor set unless $G$ is trivial or abelian of rank one. More generally, Morris \cite[Proposition~1.2 and Corollary~3.3]{MR2920992} proved that the space of bi-orderings of a countable torsion-free locally nilpotent group that is not abelian of rank at most one is a Cantor set.

\begin{example}\label{example rigid}
Let $H$ be the brace on $\Z \times \Z$ of Example~\ref{example main-examples(6)}. Here, we have $\lambda_{(a,b)}(c,d)=(c,d+ac)$. The pair $((H,+),\Lambda_H)$ is admissible with $H^2=\{0\}\times\Z$ and $H^3=0$. Furthermore, $C_1=\{0\}\times\Z\subset C_2=\Z \times \Z$ is a rigid series, since $\Lambda_H$ acts non-trivially on $C_2$. Hence, $|\LO(H,+,\circ)|=4$, although $(H,+)\cong(H,\circ)\cong\Z\times\Z$.
\end{example}

\begin{example}\label{example heisenberg}
A rigid series can exist for non-abelian additive groups. Let $G=\langle x,y,z\mid[x,y]=z,~\text{where}~ z~\text{is central}\rangle$ be the discrete Heisenberg group, with $[x,y]=xyx^{-1}y^{-1}$.  Let $\phi\in\Aut(G)$ with $\phi(x)=xz$, $\phi(y)=yx$, $\phi(z)=z$. Let $\beta:G\to\Z$ be the homomorphism with $\beta(y)=1$ and $\beta(x)=\beta(z)=0$. Then $\beta\, \phi=\beta$, and Lemma~\ref{lemma construction} gives a skew brace $H=(G,\cdot,\circ)$ with $\lambda_a=\phi^{\beta(a)}$. We can check that $H^2\subseteq\langle x,z\rangle$, $H^3\subseteq\langle z\rangle$ and $H^4=1$, and that $\langle z\rangle\subset\langle x,z\rangle\subset G$ is a rigid series. Thus, $|\LO(H, \cdot, \circ)|=8$, whereas $\LO(G)$ is a Cantor set \cite[Theorem 1.1]{MR3460331} (see also Corollary~\ref{corollary navas}).
\end{example}

\begin{example}\label{example cantor-nontrivial}
Let $H=R_2\times\Q$ be the direct product of $R_2$ with the trivial brace on $\Q$. Then $H$ is a left nilpotent brace with $\cdot\neq\circ$. Since $x^2\Q\times\{0\}$ and $\{0\}\times\Q$ are not comparable, the isolated left ideals do not form a chain. Since $H$ is countable, Theorem~\ref{theorem  cantor} shows that $\LO(H,\cdot,\circ)$ is a Cantor set.
\end{example}
\medskip

\section{Braces with additive groups of finite rank}\label{section finite-rank}

In this section, $(H, \cdot, \circ)$ is a brace with $A=(H,\cdot)$ torsion-free abelian of finite rank. Let $V=A\otimes_\Z\Q$, written additively. The map $a\mapsto a\otimes1$ embeds $A$ in $V$, and we identify $A$ with its image. Thus, every $v\in V$ satisfies $kv\in A$ for some integer $k\geq1$. Then $\Lambda=\Lambda_H$ acts on $V$ linearly, and $P\mapsto\{v\in V\mid kv\in P\text{ for some }k\geq1\}=\{a/k\mid a\in P,\ k\geq1\}$  is a bijection from $\LO(H, \cdot, \circ)$ to the set $\LO_\Lambda(V)$ of $\Lambda$-invariant orders on $V$, the inverse being the restriction to $A$. This map is well-defined, since if $kv,lv\in A$ with $k,l\geq1$, then $l(kv)=k(lv)$, so that $kv\in P$ if and only if $lv\in P$.  A convex subgroup of an order on $V$ is a $\Q$-subspace. A convex subspace is $\Lambda$-invariant since the chain of convex subspaces is finite, and an order-preserving automorphism of a finite chain is trivial. Thus, the convex subspaces of an order form a chain of submodules, and each of its successive quotients, called a \emph{level}, carries an invariant Archimedean order.
\par

Throughout this section, $V$ is regarded as a module over the group algebra $\Q[\Lambda]$, where $\lambda_a$ acts as $\lambda_a\otimes\mathrm{id}_\Q$, so that submodules are the $\Lambda$-invariant $\Q$-subspaces, and all modules are $\Q[\Lambda]$-modules. A \emph{composition series} of $V$ is a chain of submodules $0=V_0\subsetneq V_1\subsetneq\dots\subsetneq V_\ell=V$ such that each $V_i/V_{i-1}$ is a simple $\Q[\Lambda]$-module. The modules $V_i/V_{i-1}$ are the \emph{composition factors} of $V$. By the Jordan--H\"older theorem, their isomorphism classes, counted with multiplicity, do not depend on the series. We write $c(V)$ for the number of composition series of $V$. 
\par

For a simple $\Q[\Lambda]$-module $X$, let $R_X$ be the image of $\Q[\Lambda]$ in $\mathrm{End}_\Q(X)$, and let $\Sigma(X)$ be the set of $\Q$-algebra homomorphisms $\psi:R_X\to\R$ with $\psi(\Lambda)\subset\R_{>0}$. If $\Sigma(X)\neq\emptyset$, we take $\psi\in\Sigma(X)$. Since $X$ is a faithful simple $R_X$-module and $R_X$ is finite-dimensional over $\Q$, the ring $R_X$ is primitive Artinian, hence simple, by the density theorem. As $\psi(1)=1$, the kernel of $\psi$ is a proper ideal, so $\psi$ embeds $R_X$ in $\R$. Then $R_X$ is commutative and has no zero divisors, so it is a field. Furthermore, it is finite-dimensional over $\Q$, and hence is isomorphic to a real number field. Since $X$ is a simple module over the field $R_X$, we have $X\cong R_X$ as a $\Q[\Lambda]$-module.

\begin{lemma}\label{lemma levels}
Let $L\neq0$ be a module with an invariant Archimedean order. Then the image $K$ of $\Q[\Lambda]$ in $\mathrm{End}_\Q(L)$ is a real number field and there exist $\psi:K\hookrightarrow\R$ with $\psi(\Lambda)\subset\R_{>0}$ and an injective group homomorphism $f:(L,+)\to(\R,+)$ with $f(kv)=\psi(k)f(v)$ for all $k\in K$ and $v\in L$, inducing the order. In particular, $L\cong X^d$ with $X$ a simple module with $R_X=K$ and $\psi\in\Sigma(X)$. Moreover, $|\LO_\Lambda(X)|=2|\Sigma(X)|$ for every simple module $X$.
\end{lemma}

\begin{proof}
The argument is standard; compare \cite[Example~2.2]{MR2860419} and  \cite[Lemma~2.1]{MR2423810}. By H\"older's theorem, there is an injective order-preserving homomorphism $f:L\to\R$, and $f\, \phi=\psi(\phi)f$ with $\psi(\phi)>0$ for $\phi\in\Lambda$. Extending linearly gives, for each $r\in K$, a real number $\psi(r)$ with $f\, r=\psi(r)f$. Since $f\neq0$, this number is well-defined, and $\psi:K\to\R$ is a ring homomorphism. It is injective, since $\psi(r)=0$ gives $f(rL)=0$ and thus $r=0$. As $K$ is finite-dimensional over $\Q$ and is a domain, it is a field. Each submodule is a $K$-subspace, and so $L\cong K^d$, with $\Lambda$ acting through multiplication.
\par

Now let $X$ be a simple module. Every invariant order on $X$ is Archimedean, as the convex subspaces are submodules. Hence, if $X$ has an invariant order, then $\Sigma(X)\neq\emptyset$ by the first paragraph. Thus, if $\Sigma(X)=\emptyset$, then both sides of the formula are zero. Suppose that $\Sigma(X)\neq\emptyset$, and identify $X$ with the field $R_X$, as explained before the lemma. This identification does not use any order on $X$. For an invariant order on $X$, the first paragraph gives $f(k)=\psi(k)f(1)$ for all $k\in R_X$, and hence the order is induced by $\psi$ if $f(1)>0$, and by $-\psi$ if $f(1)<0$. Conversely, for each $\psi\in\Sigma(X)$, the injective homomorphisms $\psi$ and $-\psi$ induce invariant orders on $X$. Finally, suppose that $\varepsilon_1\psi_1$ and $\varepsilon_2\psi_2$ induce the same order, where $\psi_1,\psi_2\in\Sigma(X)$ and $\varepsilon_1,\varepsilon_2\in\{\pm1\}$. Then $\varepsilon_2\psi_2=c\,\varepsilon_1\psi_1$ for some $c>0$ by the uniqueness in H\"older's theorem. Evaluating at $1$ gives $\varepsilon_2=c\,\varepsilon_1$, and hence $c=1$, $\varepsilon_1=\varepsilon_2$ and $\psi_1=\psi_2$.
\end{proof}

A \emph{section} of $V$ is a module $T/S$ with submodules $S\subseteq T\subseteq V$.

\begin{lemma}\label{lemma composition}
The set $\LO_\Lambda(V)$ is non-empty if and only if $\Sigma(X)\neq\emptyset$ for each composition factor $X$ of $V$. Consequently, if $\LO_\Lambda(V)\neq\emptyset$, then $\LO_\Lambda(T/S)\neq\emptyset$ for every section $T/S$.
\end{lemma}

\begin{proof}
If $S$ and $V/S$ have invariant orders, then the lexicographic order on $V$ is invariant. Together with Lemma~\ref{lemma levels}, this gives the implication ``if'' by induction on $\dim V$. Conversely, let $V$ have an invariant order. Refining its levels $L\cong X^d$ gives a composition series whose factors $X$ satisfy $\Sigma(X)\neq\emptyset$. The Jordan--H\"older theorem gives the result, and the last assertion follows since composition factors of a section are composition factors of $V$.
\end{proof}

\begin{theorem}\label{theorem  finite-rank}
Let $(H, \cdot, \circ)$ be a left-orderable brace with $(H,\cdot)$ torsion-free abelian of finite rank, and let $V=(H,\cdot)\otimes_\Z\Q$. Then the following assertions hold:
\begin{enumerate}[label=\textup{(\arabic*)}]
\item If some section of $V$ is isomorphic to $X\oplus X$ with $X$ simple, then $|\LO(H, \cdot, \circ)|=2^{\aleph_0}$.
\item Otherwise, $c(V)$ is finite, and
$$
|\LO(H, \cdot, \circ)|=c(V)\prod_{i=1}^{\ell}2\,|\Sigma(X_i)|,
$$
where $X_1,\dots,X_\ell$ are the composition factors of $V$, counted with multiplicity, and $c(V)$ is the number of composition series of $V$ as a $\Q[\Lambda_H]$-module.
\end{enumerate}
\end{theorem}

\begin{proof}
For (1), let $T/S\cong X\oplus X$. By Lemma~\ref{lemma composition}, we can fix $\psi\in\Sigma(X)$ and invariant orders on $S$ and $V/T$. Identify $X$ with $K=R_X$. For $\theta\in\R\setminus\psi(K)$, the map $f_\theta(k_1,k_2)=\psi(k_1)+\theta\psi(k_2)$ on $K^2$ is injective and $f_\theta\, \phi=\psi(\phi)f_\theta$, and so it induces an invariant Archimedean order on $T/S$. By the uniqueness in H\"older's theorem, distinct $\theta$ give distinct orders, as $f_\theta(1,0)=1$. Combining lexicographically with the orders on $S$ and on $V/T$, we get $2^{\aleph_0}$ elements of $\LO(H, \cdot, \circ)$. Since $H$ is countable, we have $|\LO(H, \cdot, \circ)|\leq2^{\aleph_0}$.
\par

For (2), assume that no such section exists. Then for each section, the socle is multiplicity-free and thus has only finitely many simple submodules, whence, by induction on the length, $V$ has finitely many composition series (a series is a simple submodule followed by a series of the quotient). Let $P\in\LO_\Lambda(V)$. By Lemma~\ref{lemma levels}, each level is isomorphic to some $X^d$, and $d=1$ by assumption. Hence, the convex subspaces of $P$ form a composition series, and $P$ induces a $\Lambda$-invariant order on each factor. Conversely, a composition series with a choice of a $\Lambda$-invariant order on each factor determines, lexicographically, a $\Lambda$-invariant order whose convex subspaces are exactly the terms of the series, since each invariant order on a simple module is Archimedean. This gives a bijection, and Lemma~\ref{lemma levels} gives the count. Here, by the Jordan--H\"older theorem, the product $\prod_i2|\Sigma(X_i)|$ does not depend on the composition series, since $|\Sigma(X)|$ depends only on the isomorphism class of $X$.
\end{proof}

For a cyclic group $\Lambda$, the following result is due to Linnell, Rhemtulla, and Rolfsen \cite[Proposition~2.2]{MR2423810}, who proved that an automorphism of a torsion-free abelian group of finite rank preserves an order if and only if each of its eigenvalues has a positive real Galois conjugate. For $\Z^n$, see also the criterion of Levitt recorded in \cite[Section~4]{MR1835259}.

\begin{corollary}\label{corollary fr-existence}
A  brace $(H, \cdot, \circ)$ with $(H,\cdot)$ torsion-free abelian of finite rank is left-orderable if and only if, for every composition factor $X$ of $(H,\cdot)\otimes_\Z\Q$, the group $\Lambda_H$ acts on $X$ through multiplication by elements of a number field having an embedding in $\R$ under which all these elements are positive. In particular, in this case, each irreducible factor over $\Q$ of the characteristic polynomial of each $\lambda_a$ has a positive real root.
\end{corollary}

\begin{proof}
The first assertion is Lemma~\ref{lemma composition}, with the description of $\Sigma(X)$. On $X\cong R_X$, the map $\lambda_a$ is multiplication by some $u\in R_X$ with $\psi(u)>0$ for $\psi\in\Sigma(X)$, and its characteristic polynomial is a power of the minimal polynomial of $u$, which has the positive root $\psi(u)$.
\end{proof}

\begin{example}\label{example counts}
Consider the following examples:
\begin{enumerate}[label=\textup{(\arabic*)},leftmargin=*]
\item For $H_n$ of Example~\ref{example main-examples(8)}, $V=\Q^{n+1}$ is a direct sum of $n+1$ pairwise non-isomorphic one-dimensional modules, on which $\phi$ acts by $p_1,\dots,p_n,1$. Then $c(V)=(n+1)!$ and $|\Sigma(X_i)|=1$. Thus, $|\LO(H_n, +, \circ)|=2^{n+1}(n+1)!$, which is not a power of $2$ for $n\geq2$. Counts that are not powers of $2$ already occur for bi-orderings of groups, by Kopytov \cite{Kopytov} and Medvedev \cite{Medvedev}, and thus for almost trivial skew braces. For $n=1$, there are eight left-orderings.

\item Let $u=(3+\sqrt5)/2$, which is a totally positive unit in $K=\Q(\sqrt5)$. Applying Lemma~\ref{lemma construction} to $G=K\times\Z$, with $\phi$ given by 
 $\phi(k,m)=(uk,m)$ and $\beta$ being the projection to $\Z$, we obtain a brace $(H,+,\circ)$, and $V$ has composition factors $K$ and $\Q$, with $|\Sigma(K)|=2$ and $|\Sigma(\Q)|=1$, and $c(V)=2$. Hence,  $|\LO(H, +, \circ)|=2\cdot(2\cdot2)\cdot(2\cdot1)=16$.

\item Let $H$ be the brace obtained by applying Lemma~\ref{lemma construction} to $\Q^3\times\Z$ with $\phi=\mathrm{diag}(1,2,1,1)$ and $\beta$ the projection to $\Z$. Then the eigenspace of $\phi$ for the eigenvalue $1$ gives a section $X\oplus X$, and $|\LO(H, +, \circ)|=2^{\aleph_0}$.
\end{enumerate}
\end{example}
\medskip

\section{Count of left-orderings}\label{section linnell}
We now turn to the analogue of Linnell's theorem \cite{MR2765563}. As noted in Section~\ref{section intro}, by Example~\ref{example main-examples(1)} and Buttsworth's construction \cite[Theorem 3.1]{MR0279013}, there are almost trivial skew braces with exactly $\aleph_0$ left-orderings. Kazmi \cite{MR4926931} extended Buttsworth's construction to groups having exactly countably many bi-orderings with any prescribed finite Cantor--Bendixson rank at least 2, so almost trivial skew braces also realise these ranks. We now adapt this mechanism to give an example in which the additive group is abelian. In this setting, only the action on the abelian part matters, and the proof becomes a direct computation.

\begin{example}\label{example H-infinity}
Let $t=\begin{pmatrix}2&1\\1&1\end{pmatrix}$ act on $D=\Z \times \Z$. Let $\mathcal I=\Z\times\{1,2\}$ and let $A=\bigoplus_{i\in\mathcal I}\Q e_i$. For $u=(u_1,u_2)\in\Z \times \Z$, put $\pi_1^u=2^{u_1}3^{u_2}$ and $\pi_2^u=5^{u_1}7^{u_2}$. For $n\in\Z$, $k\in\{1,2\}$ and $d\in D$, define $\chi_{n,k}(d)=\pi_k^{t^{-n}d}\in\Q_{>0}$. These are homomorphisms $D\to\Q_{>0}$. Let $\Gamma=D\rtimes_t\Z$, with $(d,m)(e,r)=(d+t^me,m+r)$. Then
$$
\theta(d,m)e_{(n,k)}=\chi_{n+m,k}(d)\,e_{(n+m,k)}
$$
defines a representation of $\Gamma$ on $A$, since $\chi_{N,k}(t^me)=\chi_{N-m,k}(e)$. Let $H_\infty=A\times D\times\Z$ with the componentwise addition, and
$$
(a,d,m)\circ (b,e,r)=\big(a+\theta(d,m)b,\ d+t^me,\ m+r\big).
$$
Put $\lambda_{(a,d,m)}=\theta(d,m)\times t^m\times\mathrm{id}_\Z\in\Aut(H_\infty,+)$, so that $x\circ y=x+\lambda_x(y)$. Since $\lambda_x$ depends only on the image $\pi_\Gamma(x)=(d,m)\in\Gamma$ of $x=(a,d,m)$, since $\pi_\Gamma(x\circ y)=\pi_\Gamma(x)\pi_\Gamma(y)$, and since $(d,m)\mapsto\theta(d,m)\times t^m\times\mathrm{id}_\Z$ is a homomorphism $\Gamma\to\Aut(H_\infty,+)$, we get $\lambda_{x\circ y}=\lambda_x\lambda_y$. Hence, $(x\circ y)\circ w=x+\lambda_x(y)+\lambda_x\lambda_y(w)=x\circ(y\circ w)$, the element $0$ is the identity, $x\circ(-\lambda_x^{-1}(x))=0$, and $x\circ(y+w)=(x\circ y)-x+(x\circ w)$. Thus, $(H_\infty,+,\circ)$ is a brace with
$$
\lambda_{(a,d,m)} (b,e,r)=(\theta(d,m)b,\ t^me,\ r).
$$

Let $\mu_\pm=(3\pm\sqrt5)/2>0$ be the eigenvalues of $t$, and let $f_\pm(d_1,d_2)=(\mu_\pm-1)d_1+d_2$. Then $f_\pm$ is injective on $D$ with $f_\pm\,  t=\mu_\pm f_\pm$. Let $\mathbf{T}=\mathcal I\sqcup\{\mathbf{d},\mathbf{z}\}$, where $\mathbf{d}$ and $\mathbf{z}$ are two new symbols not in $\mathcal I$. The elements of $\mathbf{T}$ index the components of an element $x=(\sum_ia_ie_i,d,m)$ of $H_\infty$. More precisely, an index $i\in \mathcal I$ refers to the coefficient $a_i$, the symbol $\mathbf{d}$ to the component $d\in D$, and $\mathbf{z}$ to the component $m\in\Z$, that is, to the coefficient of the generator $z$ of the last factor $\Z$. In (iii) below, $\{\pm f_+,\pm f_-\}$ denotes the set of the four homomorphisms $f_+,-f_+,f_-,-f_-\colon D\to\R$. By Lemma~\ref{lemma levels}, they induce exactly the four $t$-invariant orders on $D$. Consider the data consisting of the following:
\begin{enumerate}[label=\textup{(\roman*)}]
\item A total order $\prec$ on $\mathbf{T}$ that is invariant under the shift $s$ with $s(n,k)=(n+1,k)$, $s(\mathbf{d})=\mathbf{d}$ and $s(\mathbf{z})=\mathbf{z}$.
\item Signs $\varepsilon_1,\varepsilon_2,\varepsilon_{\mathbf{z}}\in\{\pm1\}$.
\item A functional $f\in\{\pm f_+,\pm f_-\}$.
\end{enumerate}
To these data, we associate the set $P$ of non-zero $x=(\sum a_ie_i,d,m)$ whose $\prec$-largest non-zero component is positive, where the component at $(n,k)$ is $\varepsilon_ka_{(n,k)}$, the component at $\mathbf{d}$ is $f(d)$ and the component at $\mathbf{z}$ is $\varepsilon_{\mathbf{z}}m$. Clearly, $P$ is a positive cone of the additive group. Since $\theta(d,0)$ acts on $e_i$ by a positive scalar, $\theta(0,1)$ takes $e_{(n,k)}$ to $e_{(n+1,k)}$, $f\,t$ is a positive multiple of $f$ and $\prec$ is shift-invariant, $P$ is $\lambda$-invariant.
\end{example}

\begin{theorem}\label{theorem  countable-example}
Each element of $\LO(H_\infty, +, \circ)$ arises from unique data (i)--(iii) as in Example~\ref{example H-infinity}, and $|\LO(H_\infty, +, \circ)|=\aleph_0$.
\end{theorem}

\begin{proof}
Let $P\in\LO(H_\infty, +, \circ)$, extended to $W=A\oplus U$, where $U=D_\Q\oplus\Q z$ with $D_\Q=D\otimes_\Z\Q$ and $z$ generates the factor $\Z$. For $\delta\in D$, the map $\lambda_{(0,\delta,0)}$ acts diagonally on $A$ by the characters $\chi_i$ and trivially on $U$. Let $S\subseteq \mathcal{I}$ be finite and let $W_S=\bigoplus_{i\in S}\Q e_i\oplus U$. Each $\chi_{n,k}$ is injective, as $t$ is invertible and $\pi_k$ is injective by unique factorisation. For $(n,k)\neq(n',k')$, the character $\chi_{n,k}\chi_{n',k'}^{-1}$ is also injective: if $k\neq k'$, then the primes involved are distinct, and if $k=k'$ and $n\neq n'$, then $\chi_{n,k}(d)=\chi_{n',k}(d)$ forces $(t^{n'-n}-1)t^{-n'}d=0$, hence $d=0$, since no power $t^{r}$ with $r\neq0$ has eigenvalue $1$. Hence any $0\neq\delta_0\in D$ is such that $\lambda_{(0,\delta_0,0)}$ has distinct eigenvalues $\chi_i(\delta_0)\neq1$ on the $e_i$. The invariant subspaces of this operator on $W_S$ are thus sums of some of the $\Q e_i$ with a subspace of $U$. The convex subspaces of $P|_{W_S}$ form a finite chain, so they are invariant under this operator, and each level $L$ carries an invariant Archimedean order. By H\"older's theorem, there are an injective homomorphism $f\colon L\to\R$ and $c>0$ with $f(\lambda_{(0,\delta_0,0)}v)=cf(v)$ for $v\in L$. The operator is diagonalisable on $L$ with rational eigenvalues. For an eigenvector $v$ with eigenvalue $\mu$, we get $\mu f(v)=cf(v)$ with $f(v)\neq0$, so $\mu=c$, and $L$ lies in a single eigenspace. Hence, each level is either a copy of $\Q e_i$ or a section of $U$. Consequently, the sign of each $x\in W_S$ is that of its Archimedean largest component among the $a_ie_i$ and $u$.
\par

The chain of convex subspaces of $P|_U$ is finite, and hence fixed by the operator $\vartheta=\lambda_{(0,0,1)}|_U$, and the $\vartheta$-invariant subspaces of $U$ are $0,D_\Q,\Q z,U$, as the characteristic polynomial $Y^2-3Y+1$ of $t$ is irreducible over $\Q$ without root $1$. By Lemma~\ref{lemma levels}, $U$ is not itself a level, and $D_\Q$ or $U/\Q z\cong D_\Q$ is a level on which the order is induced by one of $\pm f_+,\pm f_-$. In particular, all non-zero elements of $D_\Q$ are Archimedean equivalent under $P$, and $\mathbf{d}$ and $\mathbf{z}$ are well-defined symbols for the two Archimedean classes. Thus, $P$ determines a total order on $\mathbf{T}$, by Archimedean domination, and signs on $e_i$ and $z$. Since $\lambda_{(0,0,1)}$ is an order-preserving automorphism taking $e_{(n,k)}$ to $e_{(n+1,k)}$ and fixing $D_\Q$ and $\Q z$ setwise and $z$ pointwise, the order is shift-invariant and the sign of $e_{(n,k)}$ depends only on $k$. Thus, $P$ arises from the data, and the data are determined by $P$.
\par

It remains to count the shift-invariant total orders $\prec$ on $\mathbf{T}$. On each orbit $\Z\times\{k\}$, $\prec$ is either ascending or descending in $n$. If $(n,k)\prec\mathbf{d}$ for some $n$, then this holds for all $n$ by shift-invariance, and likewise for $\mathbf{z}$. Hence, the positions of $\mathbf{d}$ and $\mathbf{z}$ relative to each other and the orbits have finitely many options. Let $\Delta=\{r\in\Z\mid(0,1)\prec(r,2)\}$, which determines the relation between the two orbits by shift-invariance. If both orbits are ascending, then $(0,1)\prec(r,2)\prec(r+1,2)$ shows that $\Delta$ is closed under $r\mapsto r+1$, and hence $\Delta$ is $\emptyset$, $\Z$ or $\{r\geq-c\}$ for some $c\in\Z$. If both are descending, the same holds with the opposite direction. If the first is ascending and the second is descending, then $(0,1)\prec(r,2)\prec(r-1,2)$ shows that $\Delta$ is closed under $r\mapsto r-1$. Moreover, $(0,1)\prec(1,1)\prec(r+1,2)$ whenever $r\in\Delta$, by shifting, and so $\Delta$ is closed under $r\mapsto r+1$. This gives $\Delta\in\{\emptyset,\Z\}$. The remaining case is symmetric. Hence, there are countably many data. Finally, all $c\in\Z$ occur. To see this, take both orbits ascending, with $(n,1)\prec(m,2)$ if and only if $n\leq m+c$, as this is induced by the injection $(n,1)\mapsto2n$, $(m,2)\mapsto2(m+c)+1$ into $\Z$, and place $\mathbf{d},\mathbf{z}$ above everything. Distinct values of $c$ give distinct orders.
\end{proof}

\begin{theorem}\label{theorem  linnell}
The following statements hold:
\begin{enumerate}[label=\textup{(\arabic*)}]
\item There exists a brace with exactly countably infinitely many left-orderings.
\item If a left-ordering of a skew brace $(H, \cdot, \circ)$ has infinitely many $\lambda$-invariant convex subgroups, then $\LO(H, \cdot, \circ)$ contains a Cantor set. Hence, if $\LO(H, \cdot, \circ)$ is countable, then every left-ordering of $H$ has only finitely many $\lambda$-invariant convex subgroups.
\item If $(H,\cdot)$ is torsion-free abelian of finite rank, or if $(H, \cdot, \circ)$ is left nilpotent with $(H,\cdot)$ torsion-free nilpotent, then $\LO(H, \cdot, \circ)$ is either finite or uncountable.
\end{enumerate}
\end{theorem}

\begin{proof}
Part (1) is Theorem~\ref{theorem  countable-example} and (2) is Theorem~\ref{theorem  chain-cantor}. For part (3), if $H$ is not left-orderable, then $\LO(H,\cdot,\circ)=\emptyset$ is finite. Suppose that $H$ is left-orderable. In the finite-rank case, the dichotomy is Theorem~\ref{theorem  finite-rank}, since $c(V)$ and all $|\Sigma(X_i)|$ are finite in its part (2). In the left nilpotent case, the pair $((H,\cdot),\Lambda_H)$ is admissible by Lemma~\ref{lemma nilpotent-admissible}. If $\LO(H,\cdot,\circ)$ is infinite, then it has no isolated points by the equivalence (1)$\Leftrightarrow$(2) of Theorem~\ref{theorem  admissible}, which does not require countability. A non-empty compact Hausdorff space without isolated points has cardinality at least $2^{\aleph_0}$, and hence $\LO(H,\cdot,\circ)$ is uncountable.
\end{proof}

\begin{remark}\label{remark limits-of-linnell}
Let $(H,\cdot,\circ)$ be a skew brace with exactly countably infinitely many left-orderings. By Theorem~\ref{theorem  linnell}(3), if $(H,\cdot)$ is abelian, then it has infinite rank, and if $(H,\cdot)$ is nilpotent, then $(H,\cdot,\circ)$ is not left nilpotent. The brace $(H_\infty, +, \circ)$ has additive group of infinite rank and is not left nilpotent, since $\lambda_{(0,0,1)}$ acts on $D$ by $t$, which is not unipotent.
\end{remark}
\medskip

\section{Bi-orderable skew braces}\label{section bi}

Let $(H, \cdot, \circ)$ be a skew brace. For each $c\in H$, define $\tau_c:H \to H$ by $\tau_c(x)=(x\circ c)\cdot c^{-1}$ for all $x \in H$. A bi-ordering $<$ of $(H,\cdot,\circ)$ (see Definition~\ref{definition  orderable}) is in particular a left-ordering, and, as in Proposition~\ref{proposition cone}, its positive cone is $P=\{x\in H\mid 1<x\}$, from which the order is recovered by $x<y\iff x^{-1}\cdot y\in P\iff\inv{x}\circ y\in P$. For a group $G$, that is, for a trivial skew brace, a positive cone $P$ of a left-ordering defines a bi-ordering if and only if $gPg^{-1}=P$ for all $g\in G$. We denote by $\BO(H, \cdot, \circ) \subseteq\LO(H,\cdot,\circ)$ the set of positive cones of bi-orderings of $H$, viewed in the power set of $H$. 

\begin{proposition}\label{proposition bi-cone}
Let $(H, \cdot, \circ)$ be a skew brace. A subset $P\subseteq H$ is the positive cone of a bi-ordering of $(H, \cdot, \circ)$ if and only if the following conditions hold:
\begin{enumerate}[label=\textup{(B\arabic*)}]
\item $P$ is a positive cone of $(H,\cdot)$ with $c\cdot P\cdot c^{-1}=P$ for all $c\in H$.
\item $\lambda_a(P)=P$ for all $a\in H$.
\item $\tau_c(P)\subseteq P$ for all $c\in H$.
\end{enumerate}
\end{proposition}

\begin{proof}
Let $<$ be a total order on $H$ that is left-invariant for $(H,\cdot)$, with positive cone $P$. It is right-invariant for $(H,\cdot)$ if and only if $c\cdot P\cdot c^{-1}=P$ for all $c\in H$, and, by Proposition~\ref{proposition cone}, it is left-invariant for $(H,\circ)$ if and only if (B2) holds. It therefore suffices to show that, if $<$ is bi-invariant for $(H,\cdot)$ and left-invariant for $(H,\circ)$, then it is right-invariant for $(H,\circ)$ if and only if (B3) holds.
\par
Assume that $<$ is right-invariant for $\circ$, and let $x\in P$ and $c\in H$. Then $1<x$ gives $c=1\circ c<x\circ c$, that is, $c^{-1}\cdot(x\circ c)\in P$. Conjugating by $c$ in $(H,\cdot)$, which preserves $P$ by (B1), gives $\tau_c(x)=(x\circ c)\cdot c^{-1}\in P$. Hence, (B3) holds.
\par
Conversely, assume (B3), and let $x<y$ and $c\in H$. By left-invariance for $\circ$, we have $1=\inv{x}\circ x<\inv{x}\circ y$, so that $w=\inv{x}\circ y\in P$. By (B3), $\tau_c(w)=(w\circ c)\cdot c^{-1}\in P$, and by (B1), $c^{-1}\cdot(w\circ c)=c^{-1}\cdot\tau_c(w)\cdot c\in P$, that is, $c<w\circ c$. Left multiplying by $x$ in $(H,\circ)$ gives $x\circ c<x\circ w\circ c=y\circ c$. Hence, $<$ is right-invariant for $\circ$.
\end{proof}

\begin{theorem}\label{theorem  bi-criterion}
Let $(H, \cdot, \circ)$ be a skew brace.  For a subset $S$ of $H$, let $T(S)$ be the smallest subset of $H$ containing $S$ and closed under multiplication, conjugation in $(H,\cdot)$, the maps $\lambda_a$ and the maps $\tau_c$. Then $(H, \cdot, \circ)$  is bi-orderable if and only if for each finite subset $\{x_1,\dots,x_n\}$ of $H\setminus\{1\}$, there are signs $\varepsilon_i$ with $1\notin T(\{x_1^{\varepsilon_1},\dots,x_n^{\varepsilon_n}\})$.
\end{theorem}

\begin{proof}
The operations involved are finitary, so that an element of $T(S)$ lies in $T(S_0)$ for a finite $S_0\subseteq S$. The proof of Proposition~\ref{proposition criterion} applies verbatim, with $T$ in place of $\sg_\lambda$, using Proposition~\ref{proposition bi-cone}.
\end{proof}

We next give a sufficient condition for bi-orderability. It extends the classical fact that residually torsion-free nilpotent groups are bi-orderable \cite{MR3560661, MR1393199}. 

\begin{theorem}\label{theorem  central-filtration}
Let $(H, \cdot, \circ)$ be a skew brace. Let $H=I_1\supseteq I_2\supseteq\cdots$ be a descending sequence of ideals of $H$ such that $\bigcap_kI_k=1$, $I_k/I_{k+1}\subseteq\Ann(H/I_{k+1})$ and $(I_k/I_{k+1},\cdot)$ is torsion-free for each $k$. Then $(H, \cdot, \circ)$ is bi-orderable.
\end{theorem}

\begin{proof}
Each $I_k/I_{k+1}$ is a torsion-free abelian group, as it is central. Choose a positive cone $Q_k$ on it. Let $P$ be the set of all $x\neq1$ such that $xI_{k+1}\in Q_k$, where $k$ is the index with $x\in I_k\setminus I_{k+1}$. Let $x\in I_k\setminus I_{k+1}$ be in $P$. If $y\in P$ lies in $I_l\setminus I_{l+1}$ with $l>k$, then $xy$ and $yx$ have the same image as $x$ in $I_k/I_{k+1}$, and if $l=k$, then $xy$ has image in $Q_k$. Hence, (B1) holds apart from the conjugation invariance, which follows from centrality. The case $l<k$ follows by exchanging $x$ and $y$. In $H/I_{k+1}$, the image $\bar x$ of $x$ lies in $\Ann(H/I_{k+1})$, so that $\lambda_{\bar a}(\bar x)=\bar x$, $\bar c\,\bar x\,\bar c^{-1}=\bar x$ and, as $\lambda_{\bar x}=\mathrm{id}$, $\tau_{\bar c}(\bar x)=(\bar x\cdot\bar c)\cdot\bar c^{-1}=\bar x$. Since the quotient map $\pi:H\to H/I_{k+1}$ satisfies $\pi\lambda_a=\lambda_{\pi(a)}\pi$ and $\pi\tau_c=\tau_{\pi(c)}\pi$, the elements $\lambda_a(x)$ and $\tau_c(x)$ lie in $xI_{k+1}\subseteq I_k\setminus I_{k+1}$ and have the same image as $x$ in $I_k/I_{k+1}$, and hence they lie in $P$. Thus $\lambda_a(P)\subseteq P$ for all $a\in H$, and equality holds since $\lambda_a^{-1}=\lambda_{\inv a}$; likewise $\tau_c(P)\subseteq P$, which is (B3). Since exactly one of $xI_{k+1},x^{-1}I_{k+1}$ lies in $Q_k$, the set $P$ is a positive cone, and Proposition~\ref{proposition bi-cone} applies.
\end{proof}

\begin{example}\label{example bi}
Let us consider some examples:
\begin{enumerate}[label=\textup{(\arabic*)},leftmargin=*]
\item For the brace on $\Z \times \Z$ of Example~\ref{example main-examples(6)}, $\tau_{(c,d)}(a,b)=(a,b+ac)$, and all four left-orderings are bi-orderings. The same holds for $R_n$, where $\tau_c(f)=f+fc$ has the same lowest term as $f$, and the filtration by powers of $x$ satisfies Theorem~\ref{theorem  central-filtration}.
\item For the brace $H_1=\Q\times\Z$ of Example \ref{example main-examples(8)} with $n=1$ and $p_1=2$, so that $\phi(a,m)=(2a,m)$, we have $\tau_{(b,r)}(a,m)=(a+(2^m-1)b,m)$. Of the eight left-orderings, the four in which $m$ dominates are bi-orderings, whereas the four in which $a$ dominates are not, as $a+(2^m-1)b$ can have any sign for $m\neq0$.
\item Since $\LO$ of the almost trivial skew brace of $G$ is $\BO(G)$, and right multiplication in $\circ$ is left multiplication in $\cdot$, we get $\BO(H, \cdot, \circ)=\LO(H, \cdot, \circ)=\BO(G)$ in this case.
\end{enumerate}
\end{example}

\begin{proposition}\label{proposition bi-archimedean}
An Archimedean bi-ordered skew brace is trivial.
\end{proposition}

\begin{proof}
Let $(H, \cdot, \circ)$ be a skew brace with an Archimedean bi-ordering.  We may assume $H\neq1$, so that $f(H)\neq0$ is unbounded. With the notation of Theorem~\ref{theorem  holder}, let $x>1$. Then $f(\tau_y(x))=f(x)+(c(x)-1)f(y)>0$ for all $y\in H$ by (B3). As $f(H)$ is an unbounded subset of $\R$ that is closed under negation, this forces $c(x)=1$. By $\inv{P}=P^{-1}$ and the fact that $c$ is a homomorphism, we get $c\equiv1$. Hence, $\lambda$ is trivial.
\end{proof}

It follows that the Archimedean orders of the brace of Example~\ref{example main-examples(9)} are not bi-orderings.
\medskip

\section{Applications to the Yang--Baxter equation}\label{section ybe}

Recall from \cite{MR3647970} that a skew brace $(H, \cdot, \circ)$ gives a bijective non-degenerate solution to the Yang--Baxter equation defined by $r_H(a,b)=(\lambda_a(b),\ \rho_b(a))$, where $\rho_b(a)=\inv{\lambda_a(b)}\circ a\circ b$ (not to be confused with the actions $\rho_k$ of Section~\ref{section burns-hale}). If $H$ is a brace, then $r_H$ is involutive.
\par

It was observed by Ced\'o, Jespers, and Okni\'nski \cite[Section~1]{MR3447734} that $\lambda$-invariant subsets of a brace also give set-theoretic solutions to the Yang--Baxter equation. For a brace, the following result is thus a special case of their observation, since in this case $\rho_b(a)=\lambda_{\lambda_a(b)}^{-1}(a)$. The point here is that the same holds for skew braces, provided that the order is bi-invariant for the additive group.

\begin{theorem}\label{theorem  subsolution}
Let $P\in\LO(H, \cdot, \circ)$ be such that the order is bi-invariant for $(H,\cdot)$. Then for all $a,b\in H$, we have
$$
\lambda_a(b)\in P\iff b\in P  \quad \textrm{and} \quad\rho_b(a)\in P\iff a\in P.
$$
In particular, $r_H(P\times P)=P\times P$, and $(P,r_H|_{P\times P})$ is a non-degenerate solution to the Yang--Baxter equation. This applies to every left-ordering of a brace.
\end{theorem}

\begin{proof}
The first equivalence is the invariance of $P$. Let $u=\lambda_a(b)$ and $v=\rho_b(a)$, so that $u\circ v=a\circ b=a\cdot u$. By left-invariance under $\circ$, we have $v>1$ if and only if $u\circ v>u$, that is, $a\cdot u>u$, that is, $u^{-1}\cdot a\cdot u>1$. By the normality of $P$ in $(H,\cdot)$, this is equivalent to $a\in P$. Thus, $r_H$ maps $P\times P$ into itself, and a pair is in $P\times P$ if and only if its image is. Since $r_H$ is bijective, it restricts to a bijection of $P\times P$, and this restriction satisfies the Yang--Baxter equation. Non-degeneracy on $P$ follows, since $\lambda_a$ and $\rho_b$ are bijections of $H$ that preserve $P$ and $H\setminus P$.
\end{proof}

We conclude by contrasting left-orderability of the brace with that of its multiplicative group for structure groups. Let $(X,r)$ be a finite non-degenerate involutive solution, written $r(x,y)=(\sigma_x(y),\kappa_y(x))$, and let $G(X,r)$ be its structure group, that is, the group generated by $X$ with defining relations $x\circ y=\sigma_x(y)\circ\kappa_y(x)$ for all $x,y\in X$. It carries a canonical structure of a brace whose additive group is free abelian on $X$, and $\lambda$ extends the permutations $\sigma_x$ of $X$ \cite{MR3177933, MR1722951}.

\begin{proposition}\label{proposition structure-group}
Let $(X,r)$ be a finite non-degenerate involutive solution to the Yang--Baxter equation. The brace $G(X,r)$ is left-orderable if and only if $r$ is the flip $r(x,y)=(y,x)$.
\end{proposition}

\begin{proof}
The image of $\lambda$ is a group of permutations of the finite set $X$, and so is finite. By Proposition~\ref{proposition necessary}(2), if $G(X,r)$ is left-orderable, then $\lambda$ is trivial. Hence, $\sigma_x=\mathrm{id}$ for all $x$, and $r(x,y)=(y,\kappa_y(x))$. As $r^2=\mathrm{id}$, we get $\kappa_y(x)=x$. The converse is clear, since then the brace is the trivial brace on a free abelian group.
\end{proof}

\begin{remark}
For a finite multipermutation solution other than the flip, the additive group of $G(X,r)$ is free abelian and the multiplicative group is left-orderable \cite{MR3572046, MR2189580}, yet $G(X,r)$ is not left-orderable as a brace.
\end{remark}
\bigskip

\section*{Declarations}

\noindent\textbf{Acknowledgements.} MS acknowledges support from the ARG MATRICS grant with grant No. ANRF/ARGM/2025/000406/MTR. 
\bigskip

\noindent\textbf{AI Declaration.}  
In the preparation of this manuscript, the authors used LLM-based tools for language refinement and assistance in identifying potential inconsistencies in the exposition. All mathematical results and proofs were developed by the authors and manually verified. The authors have carefully reviewed the manuscript and assume full responsibility for its content.
\bigskip

\noindent\textbf{Competing Interests.} There are no competing interests.

\end{document}